\documentclass[11pt]{amsart}

\usepackage[text={155mm,225mm},centering]{geometry}   

\usepackage{mathtools}
\usepackage{tikz-cd}
\usepackage{amsfonts}   
\usepackage{amsmath}
\usepackage{amsthm}
\usepackage{amssymb}
\usepackage{hyperref}
\hypersetup{hidelinks}
\usepackage{bm}
\DeclareTextSymbolDefault{\textsection}{OMS}

\newtheorem{theorem}{Theorem}
\newtheorem{proposition}[theorem]{Proposition}
\newtheorem{corollary}[theorem]{Corollary}
\newtheorem{lemma}[theorem]{Lemma}
\theoremstyle{definition}

\newtheorem{remark}[theorem]{Remark}
\newtheorem{example}[theorem]{Example}

\newtheorem*{ack}{Acknowledgements}

\numberwithin{theorem}{section}

\def\z{\mathbb{Z}}

\DeclareMathOperator{\Mod}{Mod}
\DeclareMathOperator{\PMod}{PMod}
\DeclareMathOperator{\Pic}{Pic}

\DeclareMathOperator{\GL}{GL}
\DeclareMathOperator{\Aut}{Aut}
\DeclareMathOperator{\End}{End}

\DeclareMathOperator{\Rep}{Rep}
\newcommand{\blambda}{{\bm{\lambda}}}

\newcommand{\balpha}{{\bm{\alpha}}}%

\begin{document}

\title[Morita Classes of Cyclic Kleinian Deformations]{Morita Classes of Cyclic Kleinian Deformations via Framed Quiver Varieties
}

\author[X. Chen]{Xiaojun Chen}
\author[A. Eshmatov]{Alimjon Eshmatov}
\author[F. Eshmatov]{Farkhod Eshmatov}
\author[V. Futorny]{Vyacheslav Futorny}

\address{X.C.: School of Mathematics, Sichuan University,\newline
Chengdu, Sichuan Province
610064, P.R.China\newline
\&
Department of Mathematics, New Uzbekistan University, Tashkent 100007,
Uzbekistan}
\email{xjchen@scu.edu.cn}

\address{A.E.: Department of Mathematics and Statistics, University of Toledo, Toledo, 
OH 43606, USA}
\email{alimjon.eshmatov@utoledo.edu}

\address{F.E.: Department of Mathematics, New Uzbekistan University, Tashkent 100007,
Uzbekistan}
\email{f.eshmatov@newuu.uz}

\address{V.F.: International Center for Mathematics, Southern University of Science and Technology, Shenzhen, China}
\email{vfutorny@gmail.com}

\begin{abstract}
For a finite cyclic subgroup
$\Gamma\cong\mathbb Z/m\mathbb Z$ of $\mathrm{SL}_2(\mathbb C)$ and a
regular parameter $\lambda\in Z(\mathbb C\Gamma)$, we solve the Morita
equivalence problem posed by Hodges for noncommutative deformations of the
corresponding Kleinian singularity. Writing $O_\lambda$ for the
corresponding algebra in the Crawley--Boevey--Holland framework, we use the
ideal--quiver variety correspondence and transitive automorphism actions to
classify the domains Morita equivalent to $O_\lambda$. Let $R$ be the root
system of type $A_{m-1}$, let
$\mathcal N=P^\vee\rtimes\Aut(R)$ be the full affine normalizer, and let
$\mathcal N_\lambda$ be the stabilizer of $\lambda$. We prove that the
isomorphism classes of these domains are parametrized by
$R_{\rm fr}^{+}/\mathcal N_\lambda$, where $R_{\rm fr}^{+}$ is the set of
framed positive roots.

We also characterize when the endomorphism ring of a projective right ideal
belongs to the same family: $\End_{O_\lambda}(P)\cong O_\mu$ for some
parameter $\mu$ precisely when $P$ is represented by a zero-dimensional
quiver variety. Writing
$\Delta_\lambda=\mathcal N_\lambda\cap\Aut(R)$, we identify the ideal
classes satisfying $\End_{O_\lambda}(P)\cong O_\lambda$ with the pointed
set $\Delta_\lambda\backslash\mathcal N_\lambda$. Thus nonfree projective
right ideals with endomorphism ring $O_\lambda$ exist precisely when
$\mathcal N_\lambda\neq\Delta_\lambda$. Among normalized regular
parameters, $O_\lambda$ and $O_\mu$ are Morita equivalent exactly when
$\mu\in\mathcal N\cdot\lambda$. Finally, we express the classification in
generalized Weyl algebra coordinates and refine the Conze embedding for the
standard positive-dimensional strata.
\end{abstract}

\maketitle

\tableofcontents

\section{Introduction}

Morita equivalence is one of the most fundamental equivalence relations in noncommutative algebra. Rather than comparing algebras through their multiplication structures, Morita theory identifies algebras through their module categories and therefore captures their representation-theoretic content. For a noncommutative associative  algebra $A$, the problem of determining its Morita class is consequently a classification problem of considerable structural significance: one seeks to understand all algebras that have the same module theory as $A$, together with the mechanisms producing the corresponding equivalences. This problem is closely related to the structure of projective modules and their endomorphism rings. If $P$ is a projective generator, then $\mathrm{End}_A (P)$ is Morita equivalent to $A$,  and every algebra Morita equivalent to $A$ arises in this way. The Picard group $\Pic(A)$ is the group of autoequivalences of  the category  $\Mod(A)$ of finitely generated right $A$-modules; equivalently, it is the group of isomorphism classes of
invertible $A$-bimodules under tensor product. The natural action of
$\Pic(A)$ on the category  $\Mod(A)$ 
restricts to an action on the full subcategory of finitely generated projective
modules $\PMod(A)$:

If $P\in \PMod(A)$ and $X\in \Pic(A)$, then
\[
\End_A(P\otimes_A X)\cong \End_A(P).
\]
Thus projective modules lying in the same Picard orbit have isomorphic
endomorphism rings. The converse, however, is not automatic for a
general algebra $A$, and the problem of determining when two projective
modules with isomorphic endomorphism rings lie in the same Picard orbit
is a delicate one. 
 Thus, even when the original algebra is explicitly presented, understanding its Morita class requires a simultaneous analysis of its projective ideals, their endomorphism rings, and the action of the Picard group. In general, these structures are difficult to describe explicitly.

 One of the most striking settings in which such a description is possible is provided by the first Weyl algebra. Berest and Wilson  \cite{BW1,BW2} established a remarkable  correspondence between the isomorphism classes of right
ideals of $A_1$ and disjoint union of Calogero--Moser spaces. Moreover,  this correspondence is equivariant for the action of
$G=\Aut(A_1)$. Since $G$ acts transitively on each Calogero--Moser space, the
ideal space decomposes into orbits, which together with the Stafford's isomorphism $\Pic(A_1)\cong \Aut(A_1)$ gives
a geometric classification of the endomorphism rings of ideals of
$A_1$, and hence of the domain algebras Morita equivalent to $A_1$. 
It shows in particular, that the geometry of rank-one projective modules can
be used to describe the Morita theory of the first Weyl algebra and to
relate isomorphism classes of right ideals to automorphism orbits.  

The present paper extends this perspective  to
the substantially broader class of cyclic Crawley--Boevey--Holland
deformations of Kleinian singularities. We give a complete and explicit classification of the domain algebras in the Morita class of a regular cyclic Crawley--Boevey--Holland algebra, and determine precisely which of these algebras remain within the original family of noncommutative deformations. Our results identify the Morita equivalence  with an explicit affine symmetry of the parameter space. More precisely, we show that the finite Weyl group and diagram symmetries governing isomorphism classes must be enlarged, for Morita equivalence, to the full affine normalizer. At the same time, the geometry of framed Nakajima quiver varieties provides a parameter space for all domain representatives of the resulting Morita class.

\subsection{Main results}

Let $\Gamma$ be a finite subgroup of $\mathrm{SL}_2(\mathbb C)$. For
$\lambda\in Z(\mathbb C\Gamma)$, Crawley-Boevey and Holland defined the
algebra
\[
\mathcal S_\lambda(\Gamma)
=
\mathbb C\langle x,y\rangle\ast \Gamma /(xy-yx-\lambda)
\]
and its spherical subalgebra
\[
O_\lambda(\Gamma)=e\mathcal S_\lambda e,
\]
where $e$ is the symmetrizing idempotent;
see \cite{CBH}. These algebras are
quantizations of the Kleinian singularity $\mathbb C^2/\Gamma$.
We will address 
$O_\lambda=O_\lambda(\Gamma)$ as a 
Crawley-Boevey-Holland
(CBH for short) algebra.
In the cyclic case, that is,
$\Gamma\cong\z/m\z$, these
are precisely the generalized Weyl algebras
introduced independently by Bavula
\cite{B} and Hodges \cite{H}, 
which admit an
alternative presentation $A(v)$ for a polynomial $v\in \mathbb C[h]$.

Throughout the paper we assume that $\Gamma\cong \z/m\z$ and that
the parameter $\lambda$ is \emph{regular}
(see Section~\ref{subsec:regularity} below). Under this hypothesis, $O_\lambda$ is
a simple Noetherian hereditary domain, and its right ideals are finitely generated
projective modules of rank one. We denote by $\mathcal R^\lambda_\Gamma$
the set of isomorphism classes of right ideals of $O_\lambda$.

A key input is the correspondence between ideals and Nakajima quiver
varieties. A bijection
\begin{equation}
\label{decompquiver}
\Omega:
\bigsqcup_{l\in \mathbb Z/m\mathbb Z,\ \beta\in \Sigma_l}
\mathfrak M^\lambda(Q_l,\beta)
\longrightarrow
\mathcal R^\lambda_\Gamma
\end{equation}
follows by applying the Morita equivalence \eqref{equiv} to the
correspondence of Baranovsky, Ginzburg and Kuznetsov
\cite[Theorem~1.3.12]{BGK1}, where $Q_l$ is the framed McKay quiver
obtained by adding a framing vertex at $l$, and $\beta=(1,\alpha)$
ranges over the relevant positive roots. Since we work in the cyclic
case, we use the equivariant refinement proved in \cite{E}: the map
$\Omega$ is equivariant for the automorphisms considered there. Let $G_\Gamma\subseteq\Aut_{\mathbb C}(O_\lambda)$ be the subgroup defined in
Section \ref{subsect:GenWA} via the generalized Weyl algebra presentation. This subgroup appears in the automorphism theorem of Bavula--Jordan
\cite[Theorem~3.29]{BJ}. The smaller subgroup generated by the two
triangular families is the group $G_m$ of \cite{CEET}; it already acts
transitively on every quiver variety $\mathfrak M^\lambda(Q_l,\beta)$.
 Consequently, under $\Omega$, the
image of each quiver variety $\mathfrak M^\lambda(Q_l,\beta)$ is a
single $G_\Gamma$-orbit in $\mathcal R^\lambda_\Gamma$, and every
$G_\Gamma$-orbit arises in this way:
\[
\mathcal R^\lambda_\Gamma
=
\bigsqcup_{l,\beta}
\mathcal R^\lambda_\Gamma(Q_l,\beta).
\]
Thus the labels $(l,\beta)$ parametrize the $G_\Gamma$-orbits in
$\mathcal R^\lambda_\Gamma$.

Let $R$ be the root system of type $A_{m-1}$. Following Bourbaki
\cite[Ch.~VI, \S2, no.~3]{Bou}, let
$$
\mathcal N:=P^\vee\rtimes\Aut(R)
$$
be the full affine normalizer, and set
$$
\mathcal N_\lambda:=\operatorname{Stab}_{\mathcal N}(\lambda),
\qquad
\Delta_\lambda:=\mathcal N_\lambda\cap\Aut(R).
$$
For regular $\lambda$ and $m\geq3$, $\mathcal N_\lambda$ injects into the
dihedral group of the affine Dynkin diagram; in every case it is finite, but
need not be cyclic. The significance of the subgroup
$\Aut(R)\subset\mathcal N$ comes from Theorem~\ref{BJ1}, which reformulates
the Bavula--Jordan classification in normalized CBH parameters:
$O_\lambda\cong O_\mu$ precisely when
$\mu\in\Aut(R)\cdot\lambda$. The larger group $\mathcal N$ will govern
Morita equivalence.

Our first main result gives a complete classification, up to
isomorphism, of all domain algebras Morita equivalent to $O_\lambda$,
including those that are not isomorphic to any algebra $O_\mu$ in the
cyclic CBH family.
Let $Q_{\rm aff}$ be the affine
McKay quiver of type $\widetilde A_{m-1}$, with vertex set
$I=\mathbb Z/m\mathbb Z$.
For each $l\in I$, let $Q_l$ be the framed quiver obtained from
$Q_{\rm aff}$ by adjoining a vertex $\infty$ and an arrow
$l\to \infty$. Let $\Sigma_l$ denote the set of positive roots of
$Q_l$ of the form $\beta=(1,\alpha)$, and define
$R^+_{\rm fr}:=\bigsqcup_{l\in I}\Sigma_l$.
For $\beta\in\Sigma_l$, put
\[
p(\beta):=1-\frac12(\beta,\beta),
\]
where $(\ ,\ )$ is the symmetric bilinear form of the underlying
framed graph. For regular $\lambda$,
\[
\dim_{\mathbb C}\mathfrak M^\lambda(Q_l,\beta)=2p(\beta),
\]
so $p(\beta)=0$ precisely when the corresponding quiver variety is
zero-dimensional.

\begin{theorem}[=Theorem
\ref{full-ideal-morita}]
\label{intro-full-morita}
The assignment
\[
[P]\longmapsto \End_{O_\lambda}(P)
\]
identifies the Picard orbit space of projective right ideals with the
isomorphism classes of domain algebras Morita equivalent to $O_\lambda$.
More explicitly, there are natural bijections
\[
R^+_{\rm fr}/\mathcal N_\lambda
\xrightarrow{\ \sim\ }
\mathcal R^\lambda_\Gamma/\Pic(O_\lambda)
\xrightarrow{\ \sim\ }
\left\{
[B]_{\cong}\ \middle|\
B\text{ is a domain and }B\sim_{\rm M}O_\lambda
\right\},
\]
where $\mathcal N_\lambda$ acts through the full normalizer action on the
framed root labels.
If $P$ corresponds under $\Omega$ to a point of
$\mathfrak M^\lambda(Q_l,\beta)$, then
\[
\End_{O_\lambda}(P)\cong O_\tau
\quad\text{for some parameter }\tau
\quad\Longleftrightarrow\quad
p(\beta)=0.
\]
Equivalently, the corresponding quiver variety is zero-dimensional.
\end{theorem}

The domain hypothesis forces the corresponding Morita progenerator to
have rank one; see Lemma~\ref{webber-reduction}.

The stabilizer $\mathcal N_\lambda$ also controls the self-equivalences of
$O_\lambda$. More precisely, we identify the ideals whose endomorphism
rings recover the original algebra.

\begin{theorem}[{=Theorem \ref{intrth2}+Corollary \ref{intrth2-aut}}]
\label{int1}
Let $\mathcal E_\lambda$ be the set of projective right-ideal classes
$P$ of $O_\lambda$ satisfying
\[
\End_{O_\lambda}(P)\cong O_\lambda.
\]
Then there are natural bijections of pointed sets
\[
\mathcal E_\lambda\cong
\Delta_\lambda\backslash \mathcal N_\lambda
\]
and
\[
\mathcal E_\lambda/\Aut(O_\lambda)
\cong
\Delta_\lambda\backslash \mathcal N_\lambda/\Delta_\lambda.
\]
The basepoint $[O_\lambda]$ corresponds to the distinguished coset and
double coset.
\end{theorem}

The use of a coset set is important: an isomorphism
$O_{g\lambda}\cong O_\lambda$ is determined only up to the stabilizing
isomorphism subgroup $\Delta_\lambda$, and that subgroup need not be
normal in $\mathcal N_\lambda$.

Stafford proved that a projective right ideal $I$ of the first Weyl
algebra satisfies
\[
\End_{A_1}(I)\cong A_1
\]
if and only if $I$ is cyclic \cite[Theorem~A]{S}.
Theorem~\ref{int1} gives the corresponding criterion for $O_\lambda$:
Stafford-type rigidity holds precisely when
$\mathcal N_\lambda=\Delta_\lambda$. If the inclusion is strict, every
non-base coset gives a noncyclic projective right ideal $P$ with
$\End_{O_\lambda}(P)\cong O_\lambda$. Thus the coset set measures
exactly the failure of Stafford rigidity; an explicit instance occurs
in Example~\ref{example:symmetric-C3}.

\begin{corollary}[={Corollary
\ref{aut=pic}}]
\label{picard}
There is a natural bijection of pointed sets
\[
\operatorname{Im}(\omega_{O_\lambda})\backslash\Pic(O_\lambda)
\ \cong\
\Delta_\lambda\backslash \mathcal N_\lambda,
\]
where the quotient on the left denotes the set of cosets. In
particular, the natural map
$\omega_{O_\lambda}:\Aut(O_\lambda)\to\Pic(O_\lambda)$ is surjective
if and only if $\mathcal N_\lambda=\Delta_\lambda$.
\end{corollary}

We then recover the Morita classification inside the distinguished CBH
subfamily as a consequence of the domain ideal-theoretic classification
and the extended Weyl symmetries of the framed quiver varieties.

\begin{theorem}[{=Corollary 
\ref{O-equiv}}]
\label{morita-main}

Let $\lambda$ and $\mu$ be regular normalized parameters. The algebras
$O_\lambda$ and $O_\mu$ are Morita equivalent if and only if
\[
\mu\in \mathcal N\cdot \lambda.
\]
\end{theorem}


For $m=2$, Theorem~\ref{morita-main} recovers Hodges' classification
\cite{H1}. For $m=3$, Richard and Solotar \cite{RS} described a
closely related group action. In \cite[Theorem~1.1 and \S5]{T},
Tikaradze addressed Hodges' question for classical generalized
Weyl algebras by reducing it to zero-dimensional quiver varieties.
His genericity condition is equivalent to regularity in our
notation. The very generic hypothesis in \cite[Theorem~2.4]{T}
concerns arbitrary Kleinian type. Theorem~\ref{thm:gwa-morita}
recovers, on the regular locus, the criterion that Tikaradze
later stated for polynomials with distinct roots
\cite[Theorem~1.2]{T2}.

Theorem~\ref{intro-full-morita} classifies all domains Morita
equivalent to $O_\lambda$ up to isomorphism. In this classification,
the $\mathcal N_\lambda$-orbits of framed positive roots $(l,\beta)$
with $p(\beta)=0$ correspond precisely to the cyclic CBH algebras.
Those with $p(\beta)>0$ parametrize the domains outside this family.

The Picard group assertions in \cite[Theorems~1.1 and~3.3]{T}
require a qualification. By Corollary~\ref{picard}, the natural
map $\Aut(O_\lambda)\to\Pic(O_\lambda)$ is surjective precisely
when $\mathcal N_\lambda=\Delta_\lambda$. For
$\lambda=(1/3,1/3,1/3)$, the rotation $\sigma$ fixes $\lambda$
and sends the framing at $0$ to the framing at $2$. In this case
$\Delta_\lambda$ is a reflection subgroup of
$\mathcal N_\lambda\cong D_3$. By \eqref{pic-preimage-Delta} and
Example~\ref{example:symmetric-C3}, the image of the automorphism
group is therefore a nonnormal subgroup of index three in the
Picard group.
 
 Our geometric proof
uses the ideal--quiver variety correspondence and the transitive action
of $G_\Gamma$ on the relevant Nakajima quiver varieties. We also refine
the Conze embedding on the standard strata: the standard ideal extends
to an explicit right ideal of the first Weyl algebra, and its
endomorphism ring embeds into the differential-operator ring of a
framed cusp.

\subsection{Organization of the paper}

The paper is organized as follows. In Section~\ref{sect:algebras} we
recall the Crawley--Boevey--Holland algebras, the McKay interpretation
of the parameter space and regularity condition, their realization by
deformed preprojective algebras, and their cyclic generalized Weyl
algebra presentation. In Section~\ref{sec:quivervarieties} we discuss
the associated Nakajima quiver varieties, reflection functors, and both
cyclic and diagram symmetries. In Sections~\ref{sec:classification} 
and \ref{sect:lemma}
we
classify domain representatives, compare Picard and automorphism
orbits as pointed sets, and derive the
Morita classification. Section~\ref{sec:gwa-morita} translates the
result into the language of generalized Weyl algebras $A(v)$, and
Section~\ref{sec:conze} gives the ideal-level refinement of the Conze
embedding. The appendix contains the computations for the standard
representatives and their 
Baranovsky-Ginzburg-Kuznetsov
(BGK) lattices.

\begin{ack}
This work was finished when the second and third authors
were visiting Peking University; they would like to thank Peking University
and in particular Professor Jiping Zhang
for inviting them and for offering excellent working conditions.
The first author was supported by NSFC No. 12271377.

The authors used AI to assist with checking
computations and revising portions of the proofs.
\end{ack}

\section{Cyclic CBH algebras: quiver and generalized Weyl algebra presentations}
\label{sect:algebras}

We recall the features of the Crawley--Boevey--Holland construction that
will be needed below. Let $\Gamma\subset \mathrm{SL}_2(\mathbb C)$ be as in
the preceding section, and let $I$ be the set of isomorphism classes of
irreducible $\Gamma$-modules. Writing
$$
\lambda=\sum_{i\in I}\lambda_i e_i
$$
in terms of the central primitive idempotents of $\mathbb C\Gamma$
identifies $Z(\mathbb C\Gamma)$ with $\mathbb C^I$. By the McKay
correspondence, $I$ is the vertex set of an affine Dynkin diagram and hence
determines an affine root system. We say that $\lambda$ is \emph{regular} if
\begin{equation}
\label{regularitycond}
\lambda\cdot\alpha\neq 0
\end{equation}
for every root $\alpha$ of this affine root system. Equivalently,
$\lambda$ lies on no root hyperplane.

When $\lambda$ is regular, the symmetrizing idempotent $e$ is full, and
$\mathcal S_\lambda(\Gamma)$ and $O_\lambda(\Gamma)$ are Morita equivalent
by \cite[Theorem~0.4]{CBH}. The corresponding equivalence of right module
categories is
\begin{equation}
\label{equiv}
F:\Mod(\mathcal S_\lambda)\longrightarrow \Mod(O_\lambda),
\qquad
M\longmapsto M\otimes_{\mathcal S_\lambda}\mathcal S_\lambda e=Me.
\end{equation}

From now on we assume that
$$
\Gamma\cong \mathbb Z/m\mathbb Z,
\qquad m\geq 2.
$$
We suppress $\Gamma$ from the notation and write simply
$\mathcal S_\lambda$ and $O_\lambda$. In this case the McKay graph is the
affine Dynkin diagram of type $\widetilde A_{m-1}$. We choose the cyclic
orientation and denote the corresponding quiver by $Q_{\rm aff}$. Its
vertex set is
$$
I=\mathbb Z/m\mathbb Z=\{0,1,\ldots,m-1\},
$$
and its arrows are
$$
a_i:i+1\longrightarrow i,
\qquad i\in\mathbb Z/m\mathbb Z.
$$

We fix an embedding $\Gamma\subset \mathrm{SL}_2(\mathbb C)$ so that a
generator $g$ of $\Gamma$ acts on $x$ and $y$ by multiplication by
$\varepsilon$ and $\varepsilon^{-1}$, respectively, where $\varepsilon$
is a primitive $m$-th root of unity. Let $e_0,\ldots,e_{m-1}$ be the
primitive idempotents of $\mathbb C\Gamma$, given by
\begin{equation}
\label{idemp}
e_i=\frac{1}{m}\sum_{k=0}^{m-1}\varepsilon^{ik}g^k.
\end{equation}
In particular, the symmetrizing idempotent is $e=e_0$. We write
$$
\lambda=\lambda_0e_0+\cdots+\lambda_{m-1}e_{m-1}.
$$
Then $\mathcal S_\lambda$ is the quotient of
$\mathbb C\langle x,y\rangle\ast\Gamma$ by
\begin{equation}
\label{rel1}
g^i x=\varepsilon^i xg^i,
\qquad
g^i y=\varepsilon^{-i}yg^i,
\qquad i=1,\ldots,m-1,
\end{equation}
together with the relation
$$
xy-yx=\lambda.
$$
Equivalently,
\begin{equation}
\label{relidemp}
e_i x=xe_{i+1},
\qquad
e_i y=ye_{i-1},
\qquad i\in\mathbb Z/m\mathbb Z.
\end{equation}

\subsection{Regularity and normalization in cyclic type}
\label{subsec:regularity}

Set
$$
\Lambda:=\lambda_0+\cdots+\lambda_{m-1}.
$$
For type $\widetilde A_{m-1}$, the regularity condition above can be
written explicitly as follows. The parameter $\lambda$ is regular if and
only if
$$
\Lambda\neq 0
$$
and
\begin{equation}
\label{regularity-interval}
\sum_{i\in J}\lambda_i+k\Lambda\neq 0
\end{equation}
for every nonempty proper cyclic interval $J\subset I$ and every
$k\in\mathbb Z$. Here a cyclic interval means a set of consecutive vertices
$\{i,i+1,\ldots,j\}$, with indices taken modulo $m$.

For every $t\in\mathbb C^\ast$, there is an algebra isomorphism
$$
O_{t\lambda}\cong O_\lambda.
$$
Indeed, if $c^2=t$, then the assignment
$$
x\longmapsto cx,\qquad
y\longmapsto cy,\qquad
g\longmapsto g
$$
defines an isomorphism
$$
\mathcal S_{t\lambda}\xrightarrow{\sim}\mathcal S_\lambda,
$$
and hence restricts to an isomorphism
$$
O_{t\lambda}\xrightarrow{\sim}O_\lambda.
$$
Thus, for regular $\lambda$, we may and will impose the normalization
\begin{equation}
\label{normalization}
\lambda_0+\cdots+\lambda_{m-1}=1.
\end{equation}
Under this normalization, regularity is equivalent to
$$
\sum_{i\in J}\lambda_i\notin\mathbb Z
$$
for every nonempty proper cyclic interval $J\subset I$.

When $\lambda$ is regular, $O_\lambda$ is a simple Noetherian hereditary
domain.

\subsection{The deformed preprojective algebra realization}

Let $Q$ be a quiver with vertex set $I$ and arrow set $Q_1$. For an arrow
$a:i\to j$, we denote by $t(a)=i$ and $h(a)=j$ its tail and head,
respectively. Let $\overline Q$ be the double quiver obtained from $Q$ by
adjoining a reverse arrow $a^\ast:j\to i$ for every arrow $a:i\to j$ in
$Q_1$.

Given $\lambda\in\mathbb C^I$, the deformed preprojective algebra
$\Pi^\lambda(Q)$ is defined as the quotient of $\mathbb C\overline Q$ by
the relation
\begin{equation}
\label{preproj-global}
\sum_{a\in Q_1}(aa^\ast-a^\ast a)
=
\sum_{i\in I}\lambda_i\mathfrak e_i.
\end{equation}
Equivalently, multiplying \eqref{preproj-global} by $\mathfrak e_i$ gives
the vertex-wise relations
\begin{equation}
\label{preproj-local}
\sum_{\substack{a\in Q_1\\ h(a)=i}} aa^\ast
-
\sum_{\substack{a\in Q_1\\ t(a)=i}} a^\ast a
=
\lambda_i\mathfrak e_i,
\qquad i\in I.
\end{equation}

For the cyclic quiver $Q_{\rm aff}$ defined above, we consider
$\Pi^\lambda(Q_{\rm aff})$.

\begin{theorem}[Crawley--Boevey--Holland]
\label{thm:CBH-preproj}
The assignments
$$
e_i\longmapsto\mathfrak e_i,
\qquad
x\longmapsto\sum_{i=0}^{m-1}a_i,
\qquad
y\longmapsto\sum_{i=0}^{m-1}a_i^\ast
$$
extend to an algebra isomorphism
$$
\mathcal S_\lambda\xrightarrow{\sim}\Pi^\lambda(Q_{\rm aff}).
$$
Under this isomorphism, the spherical subalgebra
$O_\lambda=e\mathcal S_\lambda e$ is identified with
$\mathfrak e_0\Pi^\lambda(Q_{\rm aff})\mathfrak e_0$. If $\lambda$ is
regular, then $\mathfrak e_0$ is a full idempotent, and therefore
$O_\lambda$ is Morita equivalent to $\Pi^\lambda(Q_{\rm aff})$.
\end{theorem}

\subsection{Generalized Weyl algebra presentation}
\label{subsect:GenWA}

For cyclic groups, the algebras $O_\lambda$ also admit a presentation as
generalized Weyl algebras,
introduced by Bavula and Jordan in
\cite{BJ}. For $v\in\mathbb C[h]$, let $A(v)$ be the
$\mathbb C$-algebra generated by $a$, $b$, and $h$ subject to the relations
\begin{equation}
\label{gwa-relations}
ah=(h-1)a,\qquad
bh=(h+1)b,\qquad
ba=v(h),\qquad
ab=v(h-1).
\end{equation}

Under the normalization \eqref{normalization}, set
$$
v_\lambda(h)
:=
\prod_{i=0}^{m-1}
\left(h+(\lambda_0+\cdots+\lambda_i)\right).
$$

\begin{proposition}
\label{prop1}
The assignments
$$
ex^m\longmapsto b,\qquad
ey^m\longmapsto a,\qquad
eyx\longmapsto h
$$
extend to an algebra isomorphism
$$
O_\lambda\xrightarrow{\sim}A(v_\lambda).
$$

Conversely, suppose that $v\in\mathbb C[h]$ satisfies
$$
v(h-1)=h(h-\alpha_1)\cdots(h-\alpha_{m-1}).
$$
Then the assignments
$$
b\longmapsto ex^m,\qquad
a\longmapsto ey^m,\qquad
h\longmapsto eyx
$$
extend to an algebra isomorphism
$$
A(v)\xrightarrow{\sim}O_\lambda,
$$
where
$$
\lambda_i=
\begin{cases}
1-\alpha_1, & i=0,\\
\alpha_i-\alpha_{i+1}, & 1\leq i\leq m-2,\\
\alpha_{m-1}, & i=m-1.
\end{cases}
$$
\end{proposition}
    \begin{proof}
We prove the first assertion by constructing the inverse map. Set
$p_i:=\lambda_0+\cdots+\lambda_i$, so that $p_{m-1}=1$, and write
$$
\bar a:=ey^m,\qquad
\bar b:=ex^m,\qquad
\bar h:=eyx.
$$
Using
$xe_i=e_{i-1}x$, $ye_i=e_{i+1}y$, and $xy=yx+\lambda$, a direct
induction gives
$$
\bar a\bar h=(\bar h-1)\bar a,
\qquad
\bar b\bar h=(\bar h+1)\bar b,
$$
and
$$
\bar b\bar a
=
\prod_{i=0}^{m-1}(\bar h+p_i)
=
v_\lambda(\bar h),
\qquad
\bar a\bar b
=
\prod_{i=0}^{m-1}(\bar h-1+p_i)
=
v_\lambda(\bar h-1).
$$
Hence the assignments
$a\mapsto\bar a$, $b\mapsto\bar b$, and $h\mapsto\bar h$ define an
algebra homomorphism
$$
\psi:A(v_\lambda)\longrightarrow O_\lambda.
$$

To prove that $\psi$ is an isomorphism, give $\mathcal S_\lambda$ the
filtration determined by $\deg x=\deg y=1$ and $\deg g=0$. Then
$$
\operatorname{gr}O_\lambda
\cong
\mathbb C[x,y]^\Gamma
=
\mathbb C[x^m,y^m,xy]
\cong
\frac{\mathbb C[A,B,H]}{(AB-H^m)}.
$$
On $A(v_\lambda)$, take $\deg a=\deg b=m$ and $\deg h=2$. Since
$v_\lambda$ is monic of degree $m$, the standard normal form for a
generalized Weyl algebra gives
$$
\operatorname{gr}A(v_\lambda)
\cong
\frac{\mathbb C[A,B,H]}{(AB-H^m)}.
$$
The associated graded map sends $A,B,H$ to $y^m,x^m,xy$, respectively,
and is therefore an isomorphism. Hence $\psi$ is an isomorphism, and its
inverse is the map in the first assertion.

For the converse, define $\lambda$ by
$$
\lambda_0=1-\alpha_1,\qquad
\lambda_i=\alpha_i-\alpha_{i+1}\quad(1\leq i\leq m-2),
\qquad
\lambda_{m-1}=\alpha_{m-1}.
$$
Then $\sum_i\lambda_i=1$, and the partial sums telescope to
$$
\lambda_0+\cdots+\lambda_i=1-\alpha_{i+1}
\quad(0\leq i\leq m-2),
\qquad
\lambda_0+\cdots+\lambda_{m-1}=1.
$$
Consequently,
$$
v_\lambda(h)
=
(h+1)\prod_{j=1}^{m-1}(h+1-\alpha_j)
=
v(h),
$$
where the last equality follows from
$v(h-1)=h(h-\alpha_1)\cdots(h-\alpha_{m-1})$. The first assertion now
gives the required isomorphism
\[
A(v)\xrightarrow{\sim}O_\lambda.
\qedhere\]
\end{proof}

We next recall the isomorphism theorem for generalized Weyl algebras that
will be used to translate the classification into CBH parameters.

\begin{theorem}[{\cite[Theorem~3.28]{BJ}}]
\label{BJ}
Let $v_1,v_2\in\mathbb C[h]$. Then $A(v_1)\cong A(v_2)$ if and only if
$$
v_2(h)=\eta v_1(\epsilon h+\beta)
$$
for some $\epsilon\in\{1,-1\}$, $\beta\in\mathbb C$, and
$\eta\in\mathbb C^\ast$.
\end{theorem}

The branch $\epsilon=-1$ has a direct interpretation in terms of the cyclic
McKay diagram. Define an involution $\iota$ of
$I=\mathbb Z/m\mathbb Z$ by
$$
\iota(i)=-i
$$
and put
$$
(\iota\lambda)_i=\lambda_{-i}.
$$

To keep track of the parameter, we write $a_\lambda,b_\lambda,h_\lambda$
for the standard generators of $A(v_\lambda)$.

\begin{lemma}[Diagram isomorphism]
\label{diagram-algebra-isomorphism}
The assignments
$$
g\longmapsto g^{-1},\qquad
x\longmapsto y,\qquad
y\longmapsto -x
$$
define an isomorphism
$$
\mathcal S_\lambda\xrightarrow{\sim}\mathcal S_{\iota\lambda}.
$$
It sends $e_i$ to $e_{-i}$ and hence fixes $e=e_0$, so it restricts to an
isomorphism
$$
O_\lambda\xrightarrow{\sim}O_{\iota\lambda}.
$$
Under the generalized Weyl algebra presentation of
Proposition~\ref{prop1}, this isomorphism acts by
$$
b_\lambda\longmapsto a_{\iota\lambda},
\qquad
a_\lambda\longmapsto(-1)^m b_{\iota\lambda},
\qquad
h_\lambda\longmapsto-h_{\iota\lambda}-\lambda_0.
$$
In particular, under the normalization
$$
\sum_{i=0}^{m-1}\lambda_i=1,
$$
we have
$$
v_{\iota\lambda}(h)
=
(-1)^m v_\lambda(-h-1-\lambda_0).
$$
\end{lemma}

\begin{proof}
The relations involving $g$ are preserved because inversion interchanges
the two characters by which $g$ acts on $x$ and $y$. Moreover,
$$
y(-x)-(-x)y=xy-yx,
$$
and
$$
\lambda=\sum_i\lambda_i e_i
$$
is sent to
$$
\sum_i\lambda_i e_{-i}=\iota\lambda.
$$
This proves the first assertion. The formulas for
$a_\lambda,b_\lambda,h_\lambda$ follow from
$$
exy=eyx+\lambda_0e.
$$
The polynomial identity then follows from the generalized Weyl algebra
relations
\[
ba=v(h),\qquad ab=v(h-1).
\qedhere\]
\end{proof}

Let $R$ be the finite root system of type $A_{m-1}$. Reformulating the
Bavula--Jordan classification in normalized CBH parameters gives the
following.

\begin{theorem}
\label{BJ1}
Assume that
$$
\sum_{i=0}^{m-1}\lambda_i
=
\sum_{i=0}^{m-1}\mu_i
=
1.
$$
Then $O_\lambda\cong O_\mu$ if and only if
$$
\mu\in\Aut(R)\cdot\lambda.
$$
For $m\geq3$,
$$
\Aut(R)=\langle W_{\rm fin},\iota\rangle,
$$
where $W_{\rm fin}\cong S_m$ and $\iota$ is the nontrivial automorphism of
the finite Dynkin diagram. For $m=2$, $\Aut(R)=W_{\rm fin}$.
\end{theorem}

\begin{proof}
Let
$$
S_\lambda
=
\{\lambda_0,\lambda_0+\lambda_1,\ldots,
\lambda_0+\cdots+\lambda_{m-1}\},
$$
and define $S_\mu$ similarly. Thus $-S_\lambda$ and $-S_\mu$ are the
multisets of roots of $v_\lambda$ and $v_\mu$, respectively. In the
$\epsilon=1$ branch of Theorem~\ref{BJ}, monicity forces $\eta=1$, and
the algebras $A(v_\lambda)$ and $A(v_\mu)$ are isomorphic precisely when
the two multisets $S_\lambda$ and $S_\mu$ agree up to a common translation.
Equivalently, the unordered configurations of the $m$ roots of the
corresponding monic polynomials agree modulo translation.

Under the normalization
$$
\sum_i\lambda_i=\sum_i\mu_i=1,
$$
a parameter is recovered from such a translated configuration by choosing
an ordering of its $m$ points and taking successive differences. Permuting
these points gives precisely the standard action of the finite Weyl group
$W_{\rm fin}\cong S_m$ on the normalized parameter space. Hence the
$\epsilon=1$ branch is equivalent to
$$
\mu\in W_{\rm fin}\cdot\lambda.
$$

If $\epsilon=-1$, monicity forces $\eta=(-1)^m$.
Lemma~\ref{diagram-algebra-isomorphism} converts the negative affine
change of roots into the $\epsilon=1$ branch for $O_{\iota\lambda}$.
Hence
$$
\mu\in W_{\rm fin}\iota\cdot\lambda.
$$
Conversely, finite Weyl transformations realize the positive branch,
while Lemma~\ref{diagram-algebra-isomorphism} realizes $\iota$. Therefore
the two branches together give precisely the orbit
\[
\Aut(R)\cdot\lambda.
\qedhere\]
\end{proof}

\subsection{Automorphisms}

We finally record the corresponding description of the automorphism group.
A polynomial $v\in\mathbb C[h]$ of degree $m$ is called
\emph{reflective} if there exists $\rho\in\mathbb C$ such that
$$
v(\rho-h)=(-1)^m v(h).
$$
Equivalently, its multiset of roots is invariant under the reflection
$$
r\longmapsto\rho-r.
$$

\begin{theorem}[{\cite[Theorem~3.29]{BJ}}]
\label{BJ-aut}
Let $v$ have degree $m$. If $v$ is not reflective, then
$$
\Aut_{\mathbb C}(A(v))
=
\langle\Theta_\nu,\Phi_{k,c},\Psi_{k,c}\rangle,
$$
where $\Theta_\nu$ is a scaling automorphism and
$\Phi_{k,c},\Psi_{k,c}$ are the two triangular families of \cite{BJ}.

If $v$ is reflective and $\rho\in\mathbb C$ satisfies
$$
v(\rho-h)=(-1)^m v(h),
$$
then
$$
\Aut_{\mathbb C}(A(v))
=
\langle\Theta_\nu,\Phi_{k,c},\Psi_{k,c},\Omega_\rho\rangle,
$$
where
$$
\Omega_\rho(a)=b,\qquad
\Omega_\rho(b)=(-1)^m a,\qquad
\Omega_\rho(h)=1+\rho-h.
$$
\end{theorem}

Transporting these automorphisms through the generalized Weyl algebra
presentation of Proposition~\ref{prop1}, we define
$$
G_\Gamma
:=
\langle\Theta_\nu,\Phi_{k,c},\Psi_{k,c}\rangle
\subseteq\Aut_{\mathbb C}(O_\lambda).
$$
Thus
$$
\Aut_{\mathbb C}(O_\lambda)=G_\Gamma
$$
in the nonreflective case.

In the reflective case, the additional automorphism corresponds, in CBH
parameters, to the diagram-reversal isomorphism
$$
O_\lambda\xrightarrow{\sim}O_{\iota\lambda}
$$
of Lemma~\ref{diagram-algebra-isomorphism}, followed by an isomorphism
arising from the $\epsilon=1$ branch of Theorem~\ref{BJ}. For $m=2$, the
negative generator already lies in $G_\Gamma$
\cite[Remark~3.30]{BJ}.

\section{Quiver varieties and Weyl group actions}
\label{sec:quivervarieties}

We now discuss the Weyl group symmetries of the framed quivers and the
associated Nakajima quiver varieties. These symmetries will play a central
role in the classification results of the next section.

\subsection{Framed quivers}

For each $l\in I$, we consider the framed quiver
\[
Q_l=Q_{\rm aff}\sqcup\{b_l:l\to\infty\}.
\]
Thus the vertex set and arrow set of $Q_l$ are
\[
I_l=I\sqcup\{\infty\},
\qquad
(Q_l)_1=\{a_i\mid i\in \mathbb Z/m\mathbb Z\}\cup\{b_l\}.
\]

\subsection{Affine and extended Weyl groups}

Let $Q_{\rm aff}$ be the affine Dynkin quiver of type
$\widetilde A_{m-1}$, with vertex set $I=\mathbb Z/m\mathbb Z$. We denote
by $W_a$ the corresponding affine Weyl group, generated by the
simple reflections $s_i$, $i\in I$.

We fix the finite Weyl subgroup $W_{\rm fin}$ of type $A_{m-1}$
generated by $s_1,\ldots,s_{m-1}$. It is naturally isomorphic to the
symmetric group $S_m$ (the subgroups obtained by omitting another
affine simple reflection are conjugate to it). We have
\[
W_a=Q^\vee\rtimes W_{\rm fin},
\]
where $Q^\vee$ denotes the coroot lattice.

The group $W_a$ acts on $\mathbb Z^m$ by
\begin{equation}
\label{wdim}
s_i\cdot(n_0,\ldots,n_{m-1})
=
(n_0,\ldots,n_{i-1}+n_{i+1}-n_i,\ldots,n_{m-1}),
\qquad i\in \mathbb Z/m\mathbb Z,
\end{equation}
where only the $i$-th component is changed and the indices are taken
modulo $m$.

Dually, $W_a$ acts on $\mathbb C^m$ by
\begin{equation}
\label{wact2}
(s_i\cdot t)_j
=
\begin{cases}
t_{i-1}+t_i, & j=i-1,\\
-t_i, & j=i,\\
t_i+t_{i+1}, & j=i+1,\\
t_j, & j\notin\{i-1,i,i+1\},
\end{cases}
\end{equation}
for $t=(t_0,\ldots,t_{m-1})\in\mathbb C^m$ when $m\geq3$. For
$m=2$, the two neighboring edges coincide and are counted with
multiplicity, so
\[
(s_i t)_i=-t_i,
\qquad
(s_i t)_{i+1}=t_{i+1}+2t_i.
\]

Following Bourbaki \cite[Ch.~VI, \S2, no.~3]{Bou}, we distinguish three groups:
\[
W_a=Q^\vee\rtimes W_{\rm fin},
\qquad
W_e:=P^\vee\rtimes W_{\rm fin},
\qquad
\mathcal N:=P^\vee\rtimes\Aut(R),
\]
where $P^\vee$ is the coweight lattice and $\Aut(R)$ 
is the full
automorphism group of the finite root system.  The middle group is the
extended affine Weyl group in Bourbaki's notation; some authors use that
name for the larger group $\mathcal N$.  Throughout this paper
$\mathcal N$ always denotes the full normalizer.  In type $A_{m-1}$,
$W_e$ is generated by
$W_a$ and the rotation $\sigma:i\mapsto i-1$ of the affine cycle.  Since
$P^\vee/Q^\vee\cong\mathbb Z/m\mathbb Z$, this may equivalently be
written
\begin{equation}
\label{extweyl}
W_e
=
\langle W_a,\sigma\mid
\sigma^m=1,\ 
\sigma s_i\sigma^{-1}=s_{i-1}\rangle.
\end{equation}
On parameters and dimension vectors we use the corresponding left
cyclic shift:
\begin{equation}
\label{cyclic}
\sigma\cdot(z_0,z_1,\ldots,z_{m-1})
=
(z_1,z_2,\ldots,z_{m-1},z_0),
\qquad
(\sigma z)_i=z_{\sigma^{-1}(i)}=z_{i+1}.
\end{equation}

The cyclic diagram also has the reversal
\[
\iota:I\longrightarrow I,
\qquad
\iota(i)=-i\pmod m.
\]
It acts on parameters and dimension vectors by
\begin{equation}
\label{diagram-action}
(\iota z)_i=z_{-i},
\qquad
\iota(z_0,z_1,\ldots,z_{m-1})
=(z_0,z_{m-1},\ldots,z_1),
\end{equation}
so on the finite Dynkin diagram it sends
$\alpha_i$ to $\alpha_{m-i}$ for $1\leq i\leq m-1$.  It satisfies
\[
\iota^2=1,
\qquad
\iota s_i\iota=s_{-i},
\qquad
\iota\sigma\iota=\sigma^{-1}.
\]
For $m\geq3$, adjoining $\iota$ gives Bourbaki's full normalizer:
\[
\mathcal N=\langle W_e,\iota\rangle
=W_e\rtimes\langle\iota\rangle.
\]
For $m\geq3$, the successive quotients are
$$
W_e/W_a
\cong
P^\vee/Q^\vee
\cong
\mathbb Z/m\mathbb Z,
\qquad
\mathcal N/W_e
\cong
\Aut(R)/W_{\rm fin}
\cong
\mathbb Z/2\mathbb Z,
$$
and
$$
\mathcal N/W_a\cong D_m,
$$
where
$$
D_m
=
\langle\sigma,\iota
\mid
\sigma^m=\iota^2=1,\ 
\iota\sigma\iota=\sigma^{-1}\rangle
$$
is the dihedral group of order $2m$. For $m=2$, the negative transformation in the
one-dimensional root coordinates already belongs to
$W_{\rm fin}(A_1)$, so $\Aut(R)=W_{\rm fin}$,
$\mathcal N=W_e$, and $\mathcal N/W_a\cong \mathbb Z/2\mathbb Z$ in the faithful
root-system action.  The arrow-reversing quiver isomorphism
still exists in this case, but it does not supply an additional element
of the normalizer.

We will use the following consequence of regularity. Set
\[
\mathcal N_\lambda:=\operatorname{Stab}_{\mathcal N}(\lambda).
\]
Since regularity excludes all affine root hyperplanes, $\operatorname{Stab}_{W_a}(\lambda)=1$.
Let
\[
q:\mathcal N\longrightarrow\mathcal N/W_a\cong D_m
\]
be the quotient map. Consequently, for $m\geq3$ the natural maps
\[
\operatorname{Stab}_{W_e}(\lambda)\longrightarrow \mathbb Z/m\mathbb Z,
\qquad
q|_{\mathcal N_\lambda}:\mathcal N_\lambda\longrightarrow D_m
\]
are injective. Thus
$\operatorname{Stab}_{W_e}(\lambda)$ is cyclic, while
$\mathcal N_\lambda$ is finite and, for
$m\geq3$, may be identified with the subgroup
$q(\mathcal N_\lambda)\leq D_m$; it need not be cyclic. We also use
\[
\Delta_\lambda
:=
\operatorname{Stab}_{\Aut(R)}(\lambda)
=
\mathcal N_\lambda\cap\Aut(R).
\]
Regularity implies that $\Delta_\lambda$ has order at most two.
When it is nontrivial, write
\[
\Delta_\lambda=\{1,\delta_\lambda\},
\qquad
\delta_\lambda=k\iota
\quad(k\in W_{\rm fin}).
\]
Thus the reflective automorphism need not represent the bare reversal
$\iota$; it represents the unique diagram-reversal class stabilizing
$\lambda$.

It is important that $\Delta_\lambda\cong \mathbb Z/2\mathbb Z$ does not by itself imply
that $q(\mathcal N_\lambda)=D_m$. Indeed, if
\[
C_\lambda:=\operatorname{Stab}_{W_e}(\lambda)
\]
and $\Delta_\lambda=\langle\delta_\lambda\rangle\cong \mathbb Z/2\mathbb Z$, then
$
\mathcal N_\lambda
=
C_\lambda\rtimes\langle\delta_\lambda\rangle.
$

Under $q$, the group $C_\lambda$ identifies with a cyclic subgroup of
order $d$ in $\mathbb Z/m\mathbb Z$, for some $d\mid m$. Consequently,
$q(\mathcal N_\lambda)$ is a dihedral group of order $2d$. For instance,
$\lambda=(1/2,1/4,1/4)$ is a normalized regular parameter for $m=3$
with $\Delta_\lambda=\langle\iota\rangle\cong \mathbb Z/2\mathbb Z$, but its only
affine-cycle symmetries are $1$ and $\iota$, so
$q(\mathcal N_\lambda)\cong \mathbb Z/2\mathbb Z$, not $D_3$.
Conversely, the equality $q(\mathcal N_\lambda)=D_m$ need not force
$\Delta_\lambda\cong \mathbb Z/2\mathbb Z$: translating a symmetric parameter by an
element of $W_a$ preserves the image of its stabilizer under $q$, but
can move every reflection out of the fixed subgroup $\Aut(R)$.
\begin{proposition}[Diagram type]
\label{prop:diagram-type}
There is a natural surjective homomorphism
$$
\varepsilon_\lambda:
\Aut_{\mathbb C}(O_\lambda)
\longrightarrow
\Delta_\lambda
$$
whose kernel is $G_\Gamma$. Consequently,
\begin{equation}
\label{aut-exact-Delta}
1\longrightarrow G_\Gamma
\longrightarrow\Aut_{\mathbb C}(O_\lambda)
\xrightarrow{\ \varepsilon_\lambda\ }
\Delta_\lambda
\longrightarrow1
\end{equation}
is exact.
\end{proposition}
\begin{proof}
By Theorem~\ref{BJ-aut}, every automorphism has positive type or, in
the reflective case, belongs to the unique negative-type coset.
We assign the identity element of $\Delta_\lambda$ to every
positive-type automorphism. A
negative-type automorphism induces a symmetry $k\iota$, with
$k\in W_{\rm fin}$, and since it is an automorphism of $O_\lambda$,
\[
k\iota\lambda=\lambda.
\]
Thus $k\iota\in\Delta_\lambda$. This element is unique: if both
$k\iota$ and $k'\iota$ fix $\lambda$, then $k'k^{-1}\in W_{\rm fin}$
fixes $\lambda$, hence is trivial because
$\operatorname{Stab}_{W_a}(\lambda)=1$. Composition of automorphisms
agrees with composition of the induced label permutations, so this
assignment is a homomorphism, and its kernel is precisely
$G_\Gamma$.

If $\Delta_\lambda$ is nontrivial, write its nonidentity element as
$\delta_\lambda=k\iota$. Composing the diagram-reversal isomorphism
with a positive-branch isomorphism corresponding to $k$ produces an
automorphism of diagram type $\delta_\lambda$, proving surjectivity.
For $m=2$, $\Delta_\lambda=1$, consistently with the fact that the
negative-type generator already belongs to $G_\Gamma$.
\end{proof}

\subsection{Nakajima quiver varieties}
\label{subsect:quivervarieties}

Fix $l\in I$. Given $\alpha\in\mathbb Z^m$ and
$\lambda\in\mathbb C^m$, we extend them to the framed quiver $Q_l$ by
setting
\[
\alpha_\infty=1,
\qquad
\lambda_\infty=-\lambda\cdot\alpha.
\]
Thus we obtain extended vectors
\[
\balpha=(1,\alpha),
\qquad
\blambda=(\lambda_\infty,\lambda),
\]
satisfying
\[
\balpha\cdot\blambda=0.
\]

A point of the Nakajima quiver variety
\[
\mathfrak M^{\blambda}(Q_l,\balpha)
\]
is represented by data on the doubled framed quiver $\overline Q_l$:

\[
\begin{tikzcd}[ampersand replacement=\&] 
\& \& \& \& \mathbb C  \arrow[bend left=10,swap]{dd}[right]{v_l} \& \& \& \&  \\
\\
\& \& \& \& \mathbb C^{\alpha_l} \arrow[bend left=10,swap]{uu}[left]{w_l} \arrow[bend left=10,swap]{dddllll}[right]{Y_l}  \arrow[bend left=10,swap]{dddrrrr}[above]{X_{l-1}}\& \& \& \&  \\ 
\\
\\
\mathbb C^{\alpha_{l+1}}  \arrow[bend left=10,swap]{uuurrrr}[above]{X_l}   \arrow[bend left=10,swap]{rr}[above]{Y_{l+1}} \&  \&    \arrow[bend left=10,swap]{ll}[below]{X_{l+1}} \mathbb C^{\alpha_{l+2}} \& \& \ldots \& \& {}  \arrow[bend left=10,swap]{rr}[above]{Y_{l-2}} \& \& \mathbb C^{\alpha_{l-1}} \arrow[bend left=10,swap]{ll}[below]{X_{l-2}} \arrow[bend left=10,swap]{uuullll}[left]{Y_{l-1}}
\end{tikzcd}
\]

More explicitly, $\mathfrak M^{\blambda}(Q_l,\balpha)$ consists of
$G(\alpha)$-orbits of tuples
\[
(X_i,Y_i,v_l,w_l)_{i\in I},
\]
where
\[
G(\alpha)=\prod_{i=0}^{m-1}\GL(\alpha_i),
\]
satisfying
\begin{align}
\label{qv1}
X_lY_l-Y_{l-1}X_{l-1}+v_lw_l
&=
\lambda_l I_{\alpha_l},
\\
\label{qv2}
X_iY_i-Y_{i-1}X_{i-1}
&=
\lambda_i I_{\alpha_i},
\qquad i\neq l,
\\
\label{qv3}
-w_lv_l
&=
\lambda_\infty .
\end{align}

For a dimension vector $\gamma$ of a framed quiver, write
\[
p(\gamma):=1-\frac12(\gamma,\gamma),
\]
where $(\ ,\ )$ is the symmetric bilinear form of the underlying
graph.
\begin{lemma}[{\cite[Corollary 1.4]{CB}}]
\label{lemmamain}
Let $\lambda\in\mathbb C^m$ be regular. Then $\mathfrak M^{\blambda}(Q_l,\balpha)$ is nonempty if and
only if $\balpha$ is a positive root of $Q_l$. In this case it is a
smooth variety, and
\[
\dim_{\mathbb C}\mathfrak M^{\blambda}(Q_l,\balpha)
=
2p(\balpha)
=
2\alpha_l
-
\sum_{i\in\mathbb Z/m\mathbb Z}
(\alpha_i-\alpha_{i+1})^2 .
\]
\end{lemma}

\subsection{Reflection functors}

When $W_a$ acts on a framed dimension vector
$\beta=(1,\alpha)$ for $Q_l$, the framing component is fixed and the
formula \eqref{wdim} acquires the framing contribution at $l$:
\[
(s_i\alpha)_i
=\alpha_{i-1}+\alpha_{i+1}+\delta_{il}-\alpha_i,
\qquad
(s_i\alpha)_j=\alpha_j\quad(j\neq i).
\]

Let $Q$ be a finite quiver with vertex set $I$ and Weyl group $W$. Let
$i\in I$ be a loop-free vertex. Suppose $\tau\in\mathbb C^I$ satisfies
$\tau_i\neq 0$, and let $\gamma\in\mathbb N^I$ satisfy
\[
\tau\cdot\gamma=0.
\]
Denote by $\Pi^\tau(Q)$ the corresponding deformed preprojective
algebra. Crawley-Boevey and Holland constructed reflection functors
\[
E_i:
\Rep(\Pi^\tau(Q),\gamma)
\longrightarrow
\Rep(\Pi^{s_i\tau}(Q),s_i\gamma),
\]
which are equivalences under the assumption $\tau_i\neq 0$
\cite[Theorem~5.1]{CBH}. These functors induce isomorphisms of quiver
varieties
\begin{equation}
\label{reflecvar}
\mathcal R_i:
\mathfrak M^\tau(Q,\gamma)
\xrightarrow{\sim}
\mathfrak M^{s_i\tau}(Q,s_i\gamma).
\end{equation}

For $s=s_{i_1}\cdots s_{i_k}\in W$, define
\[
\mathcal R_s
=
\mathcal R_{i_1}\circ\cdots\circ\mathcal R_{i_k}.
\]
Then
\begin{equation}
\label{weyl-quiv}
\mathcal R_s:
\mathfrak M^\tau(Q,\gamma)
\xrightarrow{\sim}
\mathfrak M^{s\tau}(Q,s\gamma).
\end{equation}

\subsection{Cyclic and diagram symmetries}

In the case of the framed quiver $Q_l$, the reflection functors allow
one to reduce arbitrary positive roots to roots of the form
$(1,n,\ldots,n)$.

\begin{proposition}[{\cite[Corollary 4.1]{CEET}}]
\label{propbij}
Let $\beta=(1,\alpha)\in\mathbb Z^{m+1}$ be a positive root of $Q_l$.
Then there exists $s\in W_a$ such that
\[
s(\beta)=(1,\mathbf n)=(1,n,\ldots,n)
\]
for some $n\geq 0$. Consequently, the reflection functor induces an
isomorphism
\begin{equation}
\label{reflecvarW}
\mathcal R_s:
\mathfrak M^{\blambda}(Q_l,\beta)
\xrightarrow{\sim}
\mathfrak M^{s\blambda}(Q_l,(1,\mathbf n)).
\end{equation}
In particular,
$\dim_{\mathbb C}\mathfrak M^{\blambda}(Q_l,\beta)=2n$; hence this
dimension is zero if and only if $p(\beta)=0$.
\end{proposition}

We now describe a natural cyclic symmetry of Nakajima quiver varieties.

\begin{lemma}
\label{simpimplem}
The cyclic permutation $\sigma\in\mathbb Z/m\mathbb Z$ induces an
isomorphism
\begin{equation}
\label{isom-quiv}
\mathfrak M^{\blambda}(Q_l,\beta)
\longrightarrow
\mathfrak M^{\sigma(\blambda)}
(Q_{\sigma(l)},\sigma(\beta)).
\end{equation}
Here $\sigma(l)=l-1$, and on representatives, with primes denoting the
target maps, this isomorphism is given by
\begin{equation}
\label{cyclic-nakaj}
X'_j=X_{j+1},
\qquad
Y'_j=Y_{j+1},
\qquad
v'_{l-1}=v_l,
\qquad
w'_{l-1}=w_l.
\end{equation}
\end{lemma}

\begin{proof}
The cyclic permutation $\sigma$ induces a relabeling isomorphism from
the doubled framed quiver $\overline Q_l$ to
$\overline Q_{l-1}$. Under the identification
\eqref{cyclic-nakaj}, the defining relations
\eqref{qv1}--\eqref{qv3} are transformed into the corresponding
relations defining
\[
\mathfrak M^{\sigma(\blambda)}
(Q_{\sigma(l)},\sigma(\beta)).
\]
Hence the induced map on representation spaces descends to an
isomorphism of quiver varieties.
\end{proof}

The second diagram symmetry reverses the cyclic orientation.

\begin{lemma}
\label{diagram-quiver-symmetry}
The diagram involution induces an isomorphism
$$
\mathcal D:
\mathfrak M^{\blambda}(Q_l,\balpha)
\xrightarrow{\sim}
\mathfrak M^{\iota\blambda}(Q_{-l},\iota\balpha).
$$
\end{lemma}

\begin{proof}
Identify the target vector spaces by $V'_j=V_{-j}$ and
$V'_\infty=V_\infty$. On representatives, define $\mathcal D$ by
$$
X'_j=Y_{-j-1},
\qquad
Y'_j=-X_{-j-1},
\qquad
v'_{-l}=v_l,
\qquad
w'_{-l}=w_l.
$$
For an unframed vertex $j$, we have
\begin{align*}
X'_jY'_j-Y'_{j-1}X'_{j-1}
&=Y_{-j-1}(-X_{-j-1})-(-X_{-j})Y_{-j}\\
&=X_{-j}Y_{-j}-Y_{-j-1}X_{-j-1}\\
&=\lambda_{-j}I\\
&=(\iota\blambda)_jI.
\end{align*}
At the framed vertex $j=-l$, the same calculation, together with
$v'_{-l}w'_{-l}=v_lw_l$, gives
$$
X'_{-l}Y'_{-l}
-
Y'_{-l-1}X'_{-l-1}
+
v'_{-l}w'_{-l}
=
\lambda_lI
=
(\iota\blambda)_{-l}I.
$$
The equation at the framing vertex is also preserved, since
$$
-w'_{-l}v'_{-l}
=
-w_lv_l
=
\lambda_\infty.
$$

These formulas intertwine the change-of-basis actions and hence descend
to the quotient. The inverse map is given on representatives by
$$
X_i=-Y'_{-i-1},
\qquad
Y_i=X'_{-i-1},
\qquad
v_l=v'_{-l},
\qquad
w_l=w'_{-l}.
$$
Thus $\mathcal D$ is an isomorphism.
\end{proof}

\begin{remark}
For the displayed lift, $\mathcal D^2$ sends $(X,Y)$ to $(-X,-Y)$.
Thus $\mathcal D$ realizes the involution on parameters and on the
framed-root and component labels, but need not be an involution on the
quiver variety itself.  Its square is induced by
$(x,y)\mapsto(-x,-y)$; on $O_\lambda$ this is the positive-type scaling
$\Theta_{(-1)^m}$.  It is compatible with reflection and rotation in
the form (where $\mathcal C_\sigma$ denotes the cyclic relabeling of
Lemma~\ref{simpimplem})
\[
\mathcal D\mathcal R_i\simeq\mathcal R_{-i}\mathcal D,
\qquad
\mathcal D\mathcal C_\sigma\simeq
\mathcal C_{\sigma^{-1}}\mathcal D.
\]
\end{remark}

\begin{remark}
Combining the reflection functors \eqref{weyl-quiv} with the cyclic
$\z/m\z$-action and diagram reversal above yields the full
$\mathcal N$-symmetry on parameters and component labels.  On the
quiver varieties themselves this is a lifted action whose defining
relations hold modulo the $G_\Gamma$-action.
\end{remark}

\section{Morita classification via ideals of
\texorpdfstring{$O_\lambda$}{O-lambda}}
\label{sec:classification}

In this section we classify the domains Morita equivalent to
$O_\lambda$ using the Weyl group symmetries of the associated Nakajima
quiver varieties, and identify the distinguished subfamily consisting
of algebras of the form $O_\mu$.

By the equivariant ideal--quiver variety correspondence and the
transitivity theorem of \cite{CEET}, the $G_\Gamma$-orbits on
$\mathcal R^\lambda_\Gamma$ are precisely the subsets
$
\mathcal R^\lambda_\Gamma(Q_l,\beta).
$
Equivalently,
\begin{equation}
\label{decompideals}
\mathcal R^\lambda_\Gamma
=
\bigsqcup_{l,\beta}
\mathcal R^\lambda_\Gamma(Q_l,\beta).
\end{equation}
Moreover, for any $
M,P\in \mathcal R^\lambda_\Gamma(Q_l,\beta)
$, there is an isomorphism of algebras
\begin{equation}
\label{isoideal}
\End_{O_\lambda}(M)
\cong
\End_{O_\lambda}(P).
\end{equation}
This raises the natural question of whether the endomorphism rings of
two ideals belonging to distinct $G_\Gamma$-orbits may nevertheless
be isomorphic.

\begin{lemma}
\label{reflection-endomorphism}
Let $s\in W_a$, and assume that the parameters occurring along a
chosen reduced expression for $s$ are regular. If the reflection-functor
correspondence sends
\[
P\in \mathcal R^\lambda_\Gamma(Q_l,\beta)\, 
\mapsto \, 
P'\in \mathcal R^{s\lambda}_\Gamma(Q_l,s\beta),
\]
then
\[
\End_{O_\lambda}(P)\cong \End_{O_{s\lambda}}(P').
\]
Moreover, cyclic rotation and diagram reversal identify the
corresponding endomorphism rings after applying $\sigma$ and $\iota$,
respectively, to the parameter and framed label.
\end{lemma}

\begin{proof}
It suffices to consider one generator at a time. In the
recollement of \cite[Theorem~5]{BCE}, the right ideal class
attached to a framed simple right module $L$ is represented by
$Me_0$, where $M=i^!j_!j^*L$ is an $\mathcal S_\lambda$-module.
The construction at an arbitrary framing vertex is obtained
by cyclic relabeling before taking the spherical corner
(see \cite[\S4]{T}).

Reflection away from $\infty$ intertwines this construction
with the corresponding unframed reflection functor
\cite[Lemma~4.1]{T}. For right modules one uses the same
argument, or passes to the opposite algebra by the
anti-involution interchanging each arrow with its reverse.
Rotation and diagram reversal preserve $e_\infty$, so they
intertwine the inclusion $i_*$ of the unframed module category
and the functor $j^*$ of restriction to the $e_\infty$-corner.
They therefore intertwine the adjoints $i^!$ and $j_!$ as well.

Let $\lambda'$ be the transformed parameter and $M'$ the
image of $M$ under the induced unframed equivalence.
In the case of rotation, we lift through \eqref{equiv},
relabel, and then take the $e_0$-corner at $\lambda'$,
since $\sigma$ sends $e_0$ to $e_{m-1}$.
Thus $M'e_0$ belongs to the stratum of $P'$. By
\eqref{equiv} and \eqref{isoideal},
\[
\End_{O_\lambda}(P)\cong\End_{\mathcal S_\lambda}(M)
\cong\End_{\mathcal S_{\lambda'}}(M')
\cong\End_{O_{\lambda'}}(P').
\qedhere
\]
\end{proof}

\begin{lemma}[Morita symmetry groupoid]
\label{morita-symmetry-groupoid}
For every $w\in \mathcal N$ and every regular parameter $\lambda$, the
reflection, rotation, and diagram functors give an equivalence
\[
\mathsf F_w:\Mod(O_\lambda)\xrightarrow{\sim}
\Mod(O_{w\lambda}).
\]
They are compatible with the ideal--quiver correspondence and normalize
the $G_\Gamma$-actions. Their composition laws agree with those of
$\mathcal N$ modulo $G_\Gamma$. In particular, if
$w\lambda=\lambda$, choose an invertible $O_\lambda$-bimodule $X_w$
representing $\mathsf F_{w^{-1}}$, so that
\[
-\otimes_{O_\lambda}X_w\simeq\mathsf F_{w^{-1}}.
\]
For $w,w'\in\mathcal N_\lambda$, their classes satisfy
\[
[X_w]\,\omega_{O_\lambda}(G_\Gamma)\,[X_w]^{-1}
=
\omega_{O_\lambda}(G_\Gamma)
\]
and
\[
[X_w][X_{w'}]
\in
\omega_{O_\lambda}(G_\Gamma)\,[X_{ww'}].
\]
For $\delta\in\Delta_\lambda$, the lift can be chosen as
$X_\delta={}_1(O_\lambda)_{\varphi_\delta}$, where
$\varepsilon_\lambda(\varphi_\delta)=\delta$.
\end{lemma}

\begin{proof}
By Lemma~\ref{reflection-endomorphism} and its proof, composing
the equivalences for the generators along a word for $w$ gives
an equivalence $\mathsf F_w$ acting on framed labels by $w$.

Put $A=O_\lambda$ and $\ell_0=(0,(1,\mathbf 0))$.
An autoequivalence fixing $\ell_0$ sends $A$ to a module
isomorphic to $A$, since the corresponding stratum consists
of the free class alone. The left action on this free right module identifies
$A$ with its endomorphism ring, so the bimodule is a twist $\,{}_1 A_\varphi$ for some $\varphi\in\Aut(A)$.

We claim that the autoequivalences fixing every label correspond
precisely to $\omega_A(G_\Gamma)$. Every element of $G_\Gamma$
fixes all labels. By Proposition~\ref{prop:diagram-type}, it
remains to consider the case $\Delta_\lambda=\{1,\delta\}$.
Here $\delta=k\iota$ with $k\in W_{\rm fin}$ fixes $\ell_0$
but moves the framing vertex $1$ to $-1$, since $m\geq3$.
Thus $\mathsf F_\delta$ is induced by an automorphism outside
$G_\Gamma$, accounting for the unique nontrivial coset of
$G_\Gamma$ in $\Aut(A)$. This proves the claim and gives the
asserted lift of $\delta$, since $\delta^{-1}=\delta$.

Consequently, two equivalences with the same source and target
inducing the same map on labels differ by a twist from $G_\Gamma$.
Conjugation by $\mathsf F_w$ carries the subgroup fixing all
labels onto the corresponding subgroup at $w\lambda$.
Finally, for $w,w'\in\mathcal N_\lambda$, tensoring with
$X_w\otimes_A X_{w'}$ acts on labels by
\[
\ell\longmapsto (w')^{-1}w^{-1}\ell=(ww')^{-1}\ell,
\]
which is the action of $X_{ww'}$. This proves the product formula.
\end{proof}

We shall use the following technical input, 
whose proof is postponed to 
the next section. 

\begin{lemma}
\label{standard-endrings}
Let
\[
P_{n,l}\in \mathcal R^\lambda_\Gamma(Q_l,(1,n,\ldots,n))
\]
be a standard representative.
\begin{enumerate}
\item If $n>0$, then, for every parameter $\tau$,
\[
\End_{O_\lambda}(P_{n,l})\ncong O_\tau
\]
\item If $n=0$, then
\[
\End_{O_\lambda}(P_{0,l})\cong O_{\lambda+e_0-e_l}.
\]
In particular,
\[
O_{\lambda+e_0-e_l}\cong O_{\sigma^l(\lambda)}.
\]
\end{enumerate}
\end{lemma}

We now classify when the endomorphism ring of an ideal is again one of
the algebras $O_\tau$.

\begin{theorem}
\label{intrth3}
Let $P\in \mathcal R^\lambda_\Gamma(Q_l,\beta)$.
\begin{enumerate}
\item[(1)]
If $p(\beta)\neq 0$, then
\[
\End_{O_\lambda}(P)\ncong O_\tau
\]
for any parameter $\tau$.

\item[(2)]
If $p(\beta)=0$, then
\[
\End_{O_\lambda}(P)\cong O_\tau
\]
for some parameter $\tau$.
\end{enumerate}
\end{theorem}

\begin{proof}
The proof relies on the compatibility between the Weyl group action on
Nakajima quiver varieties and the corresponding action on ideal classes.

Combining \eqref{decompquiver}, \eqref{decompideals}, and
\eqref{reflecvarW}, for $s\in W_a$ we obtain the commutative
diagram
\begin{equation}
\label{Omega}
\begin{tikzcd}[ampersand replacement=\&]
\mathfrak M^{\blambda}(Q_l,\beta)
\arrow{dd}[left]{\Omega}
\arrow{rr}[above]{\mathcal R_s}
\& \&
\mathfrak M^{s\blambda}(Q_l,s\beta)
\arrow{dd}[right]{\Omega}
\\
\\
\mathcal R^\lambda_\Gamma(Q_l,\beta)
\arrow[rr,dashed,"s"]
\& \&
\mathcal R^{s\lambda}_\Gamma(Q_l,s\beta).
\end{tikzcd}
\end{equation}
Let $\lambda'=s(\lambda)$ and let
\[
P\in \mathcal R^\lambda_\Gamma(Q_l,\beta).
\]
Denote by
\[
P'=s(P)\in \mathcal R^{\lambda'}_\Gamma(Q_l,s\beta)
\]
the corresponding ideal. Since the reflection functors induce
equivalences of the relevant module categories, we have
\[
\End_{O_\lambda}(P)
\cong
\End_{O_{\lambda'}}(P').
\]

By Proposition~\ref{propbij}, there exists $s\in W_a$ such that
\[
s(\beta)=(1,\mathbf n)=(1,n,\ldots,n)
\]
for some $n\geq 0$. Hence, after replacing $\lambda$ by
$\lambda'=s(\lambda)$ and $P$ by the corresponding ideal $P'$, we may
assume that
\[
P'\in \mathcal R^{\lambda'}_\Gamma(Q_l,(1,\mathbf n)).
\]
Since
\[
\dim_{\mathbb C}
\mathfrak M^{\blambda}(Q_l,\beta)
=
2p(\beta)
=
2n,
\]
we have $p(\beta)=n$.

If $p(\beta)=0$, then $n=0$. Therefore, by
Lemma~\ref{standard-endrings},
$
\End_{O_{\lambda'}}(P')
\cong
O_{\lambda'+e_0-e_l},
$
and hence
\[
\End_{O_\lambda}(P)\cong O_\tau
\]
for some parameter $\tau$.

If $p(\beta)\neq 0$, then $n>0$. Therefore, 
again by
Lemma~\ref{standard-endrings},
$
\End_{O_{\lambda'}}(P')
$ is not isomorphic to any algebra $O_\tau$. Hence
\[
\End_{O_\lambda}(P)\ncong O_\tau
\]
for every parameter $\tau$.
\end{proof}

We next identify the ideals whose endomorphism rings recover the
original algebra.

Let $\Aut(O_\lambda)$ act on right-module classes from the right by
\[
[P]\cdot\varphi
:=
\bigl[P\otimes_{O_\lambda}{}_1(O_\lambda)_\varphi\bigr].
\]
For an ideal representative, this is the class of
$\varphi^{-1}(P)$.

\begin{theorem}
\label{intrth2}
Let
\[
\mathcal E_\lambda
=
\{\,P\in\mathcal R^\lambda_\Gamma
\mid
\End_{O_\lambda}(P)\cong O_\lambda\,\}.
\]
Then the ideal--quiver correspondence induces a basepoint-preserving
bijection
\[
\eta_\lambda:
\mathcal E_\lambda
\xrightarrow{\sim}
\Delta_\lambda\backslash \mathcal N_\lambda.
\]
It is equivariant in the sense that
\[
\eta_\lambda([P]\cdot\varphi)
=
\eta_\lambda([P])\,\varepsilon_\lambda(\varphi).
\]
In particular, $G_\Gamma$ fixes every element of
$\mathcal E_\lambda$.
The basepoint $[O_\lambda]$ corresponds to the coset
$\Delta_\lambda$.
\end{theorem}

\begin{proof}
Let $P$ belong to the component labelled by $(l,\beta)$. By
Theorem~\ref{intrth3}, a necessary condition is $p(\beta)=0$. Choose
$s\in W_a$ such that
\[
s(\beta)=(1,\mathbf 0),
\]
and put $g=\sigma^l s\in W_e$. The reflection and cyclic
compatibilities, together with Lemma~\ref{standard-endrings}, give
\[
\End_{O_\lambda}(P)\cong O_{g\lambda}.
\]
By Theorem~\ref{BJ1}, this endomorphism ring is isomorphic to
$O_\lambda$ if and only if there is a $k\in\Aut(R)$ such that
\[
k g\lambda=\lambda,
\]
or equivalently $kg\in \mathcal N_\lambda$. The element $kg$ is determined only
up to left multiplication by
$\mathcal N_\lambda\cap\Aut(R)=\Delta_\lambda$.  This description is
independent of the chosen reduction $s$: two reductions differ by the
finite parabolic stabilizing $(1,\mathbf0)$; conjugating that parabolic
by $\sigma^l$ identifies it with $W_{\rm fin}\subset\Aut(R)$, so the
resulting change in $g$ is absorbed by the inverse change in $k$. Hence the
$G_\Gamma$-component of $P$ determines a well-defined coset
\[
\Delta_\lambda kg\in\Delta_\lambda\backslash \mathcal N_\lambda.
\]

Conversely, write $h\in \mathcal N_\lambda$ as $h=kg$ with
$k\in\Aut(R)$ and $g\in W_e$. Reversing the preceding
construction produces a real-root component whose endomorphism ring is
$O_{g\lambda}\cong O_\lambda$. The transitivity theorem of \cite{CEET}
identifies this component with one orbit of the subgroup generated by
the two triangular families, and hence with one $G_\Gamma$-orbit.
Moreover, the reflection and rotation isomorphisms identify it with
the trivial quiver variety
\[
\mathfrak M^{g\blambda}(Q_0,(1,\mathbf0)),
\]
which is a single point. Thus every $G_\Gamma$-component contributing
to $\mathcal E_\lambda$ is a point, and $G_\Gamma$ fixes
$\mathcal E_\lambda$ pointwise. The two constructions are inverse.
The base coset is represented by the trivial component
$(0,(1,\mathbf0))$, whose unique ideal class is the free module
$O_\lambda$; this is exactly the cyclic class. Finally, the
compatibility of the reflection, rotation, and diagram lifts gives
\[
\eta_\lambda([P]\cdot\varphi)
=
\eta_\lambda([P])\,\varepsilon_\lambda(\varphi),
\]
which proves the equivariance assertion.

For later use, let $h\in\mathcal N_\lambda$ and let $X_h$ be
as in Lemma~\ref{morita-symmetry-groupoid}. Since
\[
(X_h)_{O_\lambda}\cong\mathsf F_{h^{-1}}(O_\lambda),
\]
its label is $h^{-1}\ell_0$, where $\ell_0=(0,(1,\mathbf 0))$.
As $h$ sends this label to $\ell_0$, the definition of
$\eta_\lambda$ gives
\begin{equation}
\label{eta-Xh}
\eta_\lambda([(X_h)_{O_\lambda}])
=
\Delta_\lambda h.
\end{equation}
\end{proof}

\begin{corollary}
\label{intrth2-aut}
The action of $\Aut(O_\lambda)$ on $\mathcal E_\lambda$ factors through
the diagram-type homomorphism $\varepsilon_\lambda$, and there is a
basepoint-preserving bijection
\[
\mathcal E_\lambda/\Aut(O_\lambda)
\xrightarrow{\sim}
\Delta_\lambda\backslash
\mathcal N_\lambda/
\Delta_\lambda.
\]
\end{corollary}

\begin{proof}
Under the bijection of Theorem~\ref{intrth2}, twisting by
$\varphi\in\Aut(O_\lambda)$ changes the isomorphism label by right
multiplication by $\varepsilon_\lambda(\varphi)$. By
Proposition~\ref{prop:diagram-type}, the image of
$\varepsilon_\lambda$ is $\Delta_\lambda$. Its orbits on
$\Delta_\lambda\backslash\mathcal N_\lambda$ are therefore the
displayed double cosets.
\end{proof}

\subsection{Picard groups}

We next determine the Picard action. For a $\mathbb C$-algebra $A$,
twisting the right action gives a homomorphism
\begin{equation}
\label{somegaeq}
\omega_A:
\Aut(A)\to \Pic(A),
\qquad
\sigma\mapsto {}_1(A)_\sigma,
\end{equation}
whose kernel is the group of inner automorphisms. In particular,
$\omega_A$ is injective whenever the only units of $A$ are nonzero
scalars.

The following result is standard; see, for example,
\cite[Theorem~37.16]{Re}.

\begin{lemma}
\label{thmfro}
Let $(X),(Y)\in \Pic(A)$. Then
\[
X_A\cong Y_A
\]
if and only if
\[
(Y)\in \operatorname{Im}(\omega_A)\cdot (X).
\]
Equivalently, the fibres of the forgetful map from invertible
bimodules to their underlying right-module classes are the cosets
of $\operatorname{Im}(\omega_A)$ in $\Pic(A)$.
\end{lemma}

Using this result, Stafford proved \cite[Corollary~E]{S} that
$\omega_A$ is bijective for the first Weyl algebra. For
$A=O_\lambda$, Proposition~\ref{prop:diagram-type} gives
\[
[\Aut_{\mathbb C}(A):G_\Gamma]
=|\Delta_\lambda|\leq2.
\]
Thus $G_\Gamma=\Aut_{\mathbb C}(A)$ in the nonreflective case; for
$m\geq3$, the reflective case contributes one additional coset of
negative diagram type.

For $A=O_\lambda$, the standard filtration has associated graded
algebra $\mathbb C[x,y]^\Gamma$, whose only units are nonzero scalars.
It follows that $A^\times=\mathbb C^\ast$, so $\omega_A$ is injective.

\begin{theorem}[Picard symmetry sequence]
\label{picard-symmetry-sequence}
Let $A=O_\lambda$. Then
there is a surjective homomorphism
$
\chi_\lambda:\Pic(A)\longrightarrow \mathcal N_\lambda
$
for which
\begin{equation}
\label{pic-exact-Gamma}
1\longrightarrow G_\Gamma
\xrightarrow{\ \omega_A\ }
\Pic(A)
\xrightarrow{\ \chi_\lambda\ }
\mathcal N_\lambda
\longrightarrow1
\end{equation}
is exact. Moreover
$
\chi_\lambda\circ\omega_A
=
\varepsilon_\lambda
$
where $\Delta_\lambda$ is viewed as a subgroup of
$\mathcal N_\lambda$. In particular,
\[
\chi_\lambda\bigl(\omega_A(\Aut(A))\bigr)=\Delta_\lambda.
\]
Indeed,
\[
\chi_\lambda^{-1}(\Delta_\lambda)=\omega_A(\Aut(A)).
\]
\end{theorem}

\begin{proof}
Let $X$ be invertible. Its underlying right module belongs to
$\mathcal E_\lambda$. By Theorem~\ref{intrth2}, there is an
$h\in\mathcal N_\lambda$ such that $(X_h)_A\cong X_A$. Hence
Lemma~\ref{thmfro} gives
\[
X\cong\omega_A(\varphi)\otimes_A X_h
\]
for some $\varphi\in\Aut(A)$. Put
$\delta=\varepsilon_\lambda(\varphi)$. By the compatible choice of
$X_\delta$ in Lemma~\ref{morita-symmetry-groupoid},
\[
\omega_A(G_\Gamma)[X]
=
\omega_A(G_\Gamma)[X_{\delta h}].
\]
Since $G_\Gamma=\ker\varepsilon_\lambda$ is normal in $\Aut(A)$ and
the symmetry bimodules normalize $\omega_A(G_\Gamma)$ by
Lemma~\ref{morita-symmetry-groupoid}, this factorization shows that
$\omega_A(G_\Gamma)$ is normal in $\Pic(A)$. The composition relations
in that lemma therefore make
\[
\Xi_\lambda:
\mathcal N_\lambda
\longrightarrow
\Pic(A)/\omega_A(G_\Gamma),
\qquad
h\longmapsto\omega_A(G_\Gamma)[X_h],
\]
a homomorphism. Changing a compatible choice of $X_h$ changes its
class by an element of $\omega_A(G_\Gamma)$, so $\Xi_\lambda$ is
well defined; the displayed factorization shows that it is
surjective.

Suppose that $\Xi_\lambda(h)=1$. Then $X_h\in\omega_A(G_\Gamma)$, so
$(X_h)_A$ is free. By \eqref{eta-Xh},
$$
\Delta_\lambda h=\Delta_\lambda,
$$
and hence $h\in\Delta_\lambda$. For $h\in\Delta_\lambda$, choose
$\varphi_h\in\Aut(A)$ with
$\varepsilon_\lambda(\varphi_h)=h$ and
$X_h=\omega_A(\varphi_h)$. Since $\Xi_\lambda(h)=1$, we have
$
\omega_A(\varphi_h)\in\omega_A(G_\Gamma).
$
The injectivity of $\omega_A$ therefore gives
$\varphi_h\in G_\Gamma$, and consequently
$
h=\varepsilon_\lambda(\varphi_h)=1.
$
Thus $\Xi_\lambda$ is injective.

Define $\chi_\lambda$ as the quotient map
$\Pic(A)\to\Pic(A)/\omega_A(G_\Gamma)$ followed by
$\Xi_\lambda^{-1}$. This proves \eqref{pic-exact-Gamma}. For
$\varphi\in\Aut(A)$, the compatible diagram lift gives
\[
\chi_\lambda(\omega_A(\varphi))
=
\varepsilon_\lambda(\varphi),
\]
which proves the remaining assertions.

Finally, if $\chi_\lambda(X)\in\Delta_\lambda$, choose
$\varphi\in\Aut(A)$ with
$\varepsilon_\lambda(\varphi)=\chi_\lambda(X)$. Then
$X\omega_A(\varphi)^{-1}\in\omega_A(G_\Gamma)$, so
$X\in\omega_A(\Aut(A))$. The reverse inclusion follows from the
compatibility just proved. Hence
\begin{equation}
\label{pic-preimage-Delta}
\chi_\lambda^{-1}(\Delta_\lambda)
=
\omega_A(\Aut(A)).
\end{equation}
\end{proof}

\begin{corollary}
\label{aut=pic}
There are natural bijections of pointed sets
\[
\operatorname{Im}(\omega_{O_\lambda})\backslash
\Pic(O_\lambda)
\ \cong\
\Delta_\lambda\backslash \mathcal N_\lambda
\]
and
\[
\mathcal E_\lambda/\Aut(O_\lambda)
\ \cong\
\Delta_\lambda\backslash \mathcal N_\lambda/\Delta_\lambda.
\]
The basepoint is the free class $[O_\lambda]$, equivalently the
isomorphism class of every nonzero principal, or cyclic, right ideal.
\end{corollary}

\begin{proof}
The first bijection follows from
\eqref{pic-preimage-Delta} and the Picard symmetry sequence. The second
is Corollary~\ref{intrth2-aut}. Finally, since $O_\lambda$ is a domain,
multiplication by a nonzero element $a\in O_\lambda$ identifies
$O_\lambda$ with the principal right ideal $aO_\lambda$.
\end{proof}

\begin{remark}
Neither coset space in Corollary~\ref{aut=pic} is asserted to be a
group. In general $\Delta_\lambda$ need not be normal in the possibly
dihedral group $\mathcal N_\lambda$; correspondingly,
$\omega_{O_\lambda}(\Aut(O_\lambda))$ need not be normal in
$\Pic(O_\lambda)$. Thus there is no exact sequence with the full
automorphism group as kernel unless an additional normality statement
is available.
\end{remark}

\begin{example}[The symmetric $\mathbb Z/3\mathbb Z$ parameter]
\label{example:symmetric-C3}
Let
\[
\lambda=(1/3,1/3,1/3),
\qquad
A=O_\lambda\cong A(v_\lambda).
\]
This parameter is regular, since every nonempty proper cyclic-interval
sum is $1/3$ or $2/3$. Both $\sigma$ and $\iota$ fix $\lambda$. Since
$q|_{\mathcal N_\lambda}$ is injective and
$\langle\sigma,\iota\rangle$ maps onto $D_3$, we have
\[
\mathcal N_\lambda=\langle\sigma,\iota\rangle\cong D_3,
\qquad
\Delta_\lambda=\langle\iota\rangle\cong C_2.
\]
Moreover,
\[
v_\lambda(h)=(h+1/3)(h+2/3)(h+1),
\qquad
v_\lambda(-4/3-h)=-v_\lambda(h).
\]
Its distinct roots have no integral differences, so $v_\lambda$ is
generic in the sense of \cite{T}. Thus the diagram-reversal
automorphism has nontrivial diagram type,
$\varepsilon_\lambda$ is surjective, and
\[
\Aut(A)/G_\Gamma\cong\Delta_\lambda\cong C_2.
\]

The three elements of $\mathcal E_\lambda$ are represented by
\[
P_0=A,\qquad
P_1=aA+h(h-\tfrac13)A,\qquad
P_2=aA+hA.
\]
Indeed, Lemma~\ref{standard-endrings}
gives
\[
\End_A(P_l)
\cong O_{\lambda+e_0-e_l}
\cong O_{\sigma^l\lambda}
=A
\qquad(l=0,1,2).
\]
Under the bijection of Theorem~\ref{intrth2},
\[
[P_l]\longmapsto\Delta_\lambda\sigma^l.
\]
Consequently, $P_1$ and $P_2$ are distinct nonfree, hence noncyclic,
right-ideal classes whose endomorphism rings are isomorphic to $A$.
The nontrivial diagram-type automorphism interchanges them, because
\[
\Delta_\lambda\sigma\iota
=\Delta_\lambda\sigma^{-1}
=\Delta_\lambda\sigma^2.
\]
Therefore
\[
\Delta_\lambda\backslash D_3/\Delta_\lambda
=
\{\Delta_\lambda,\ \Delta_\lambda\sigma\Delta_\lambda\},
\]
so $\mathcal E_\lambda$ has three classes but only two
$\Aut(A)$-orbits: the free class and the orbit
$\{[P_1],[P_2]\}$.
\end{example}

\begin{corollary}
\label{aut=pic-trivial}
The natural map
\[
\omega_{O_\lambda}:\Aut(O_\lambda)\longrightarrow\Pic(O_\lambda)
\]
is surjective if and only if $\mathcal N_\lambda=\Delta_\lambda$.
\end{corollary}

\begin{corollary}
\label{framed-root-orbits}
Put $R_{\rm fr}^{+}=\bigsqcup_{l\in I}\Sigma_l$. There are natural
bijections
\[
\mathcal R^\lambda_\Gamma/G_\Gamma
\cong R_{\rm fr}^{+},
\qquad
\mathcal R^\lambda_\Gamma/\Aut(O_\lambda)
\cong R_{\rm fr}^{+}/\Delta_\lambda,
\]
and
\[
\mathcal R^\lambda_\Gamma/\Pic(O_\lambda)
\cong
R_{\rm fr}^{+}/\mathcal N_\lambda.
\]
Here $\Delta_\lambda$ and $\mathcal N_\lambda$ act through the isomorphism and
full Morita symmetries, respectively.
\end{corollary}

\begin{proof}
The orbits of the subgroup generated by the two triangular families in
$\mathcal R^\lambda_\Gamma$ are
precisely the subsets $\mathcal R^\lambda_\Gamma(Q_l,\beta)$, indexed
by $l\in I$ and $\beta\in\Sigma_l$, by \cite{E,CEET}; hence the same is
true for $G_\Gamma$. Proposition~\ref{prop:diagram-type} and
Theorem~\ref{picard-symmetry-sequence} identify the additional full
automorphism and Picard actions on these labels with
$\Delta_\lambda$ and $\mathcal N_\lambda$. Successive quotienting gives the
three displayed orbit spaces.
\end{proof}

We now explain why ideals classify precisely the domain representatives
of the Morita class.

\begin{lemma}[Rank-one reduction]
\label{webber-reduction}
Let $A=O_\lambda$, with $\lambda$ regular, and let $P$ be a nonzero
finitely generated projective right $A$-module. Then $\End_A(P)$ is a
domain if and only if $P$ has rank one. In that case $P$ is isomorphic
to a nonzero projective right ideal of $A$.
\end{lemma}

\begin{proof}
By Webber's theorem \cite[Theorem~1]{Web}, applied to $A^{\rm op}$,
there is a nonzero projective right ideal $I$ such that
$P\cong A^{r-1}\oplus I$, where $r=\operatorname{rk}P$. If $r>1$,
projection onto a free summand is a nontrivial idempotent of
$\End_A(P)$, so $\End_A(P)$ is not a domain. If $r=1$, then $P\cong I$,
and extension to the quotient division ring $Q(A)$ embeds
$\End_A(I)$ in $Q(A)$; hence $\End_A(P)$ is a domain.
\end{proof}

The framed-root quotient is therefore the natural parameter space for
the domain representatives of the Morita class.

\begin{theorem}[Domain Morita classification by framed roots]
\label{full-ideal-morita}
The assignment $P\mapsto \End_{O_\lambda}(P)$ induces a bijection
between the Picard orbit space
$\mathcal R^\lambda_\Gamma/\Pic(O_\lambda)$ and the set of isomorphism
classes of domain algebras Morita equivalent to $O_\lambda$.
Consequently, there is a natural bijection
\[
\left\{
[B]_{\cong}\ \middle|\
B\text{ is a domain and }B\sim_{\rm M}O_\lambda
\right\}
\xrightarrow{\ \sim\ }
\left(\bigsqcup_{l\in I}\Sigma_l\right)/\mathcal N_\lambda .
\]
\end{theorem}

\begin{proof}
By Morita theory, every algebra Morita equivalent to $O_\lambda$ is
the endomorphism ring of a finitely generated projective generator. If
this endomorphism ring is a domain, Lemma~\ref{webber-reduction}
forces the generator to have rank one, and hence to be a projective
right ideal. Conversely, the endomorphism ring of every nonzero
projective right ideal is a domain by the same lemma.

If two ideals lie in the same Picard orbit, then their endomorphism
rings are isomorphic, since tensoring with an invertible bimodule is an
autoequivalence of $\Mod(O_\lambda)$.

Conversely, suppose that
\[
\End_{O_\lambda}(P)\cong \End_{O_\lambda}(Q)
\]
for two right ideals $P,Q\in \mathcal R^\lambda_\Gamma$. Put
\[
B=\End_{O_\lambda}(P),
\qquad
C=\End_{O_\lambda}(Q).
\]
The modules $P$ and $Q$ are rank-one projective generators, since
$O_\lambda$ is a simple hereditary domain. Thus $P$ and $Q$ define
Morita equivalences
\[
\Mod(B)\simeq \Mod(O_\lambda),
\qquad
\Mod(C)\simeq \Mod(O_\lambda).
\]
After identifying $B$ and $C$ by the given isomorphism, the composition
of these equivalences gives a Morita autoequivalence of
$\Mod(O_\lambda)$, hence an element of $\Pic(O_\lambda)$. By
construction this autoequivalence sends $P$ to $Q$. Therefore $P$ and
$Q$ lie in the same Picard orbit.

The final displayed bijection follows from
Corollary~\ref{framed-root-orbits}.
\end{proof}

We now recover the Morita classification within the distinguished
subfamily of cyclic CBH algebras.

\begin{corollary}
\label{O-equiv}
Let $\lambda$ and $\mu$ be regular and normalized by
$\sum_i\lambda_i=\sum_i\mu_i=1$. Then $O_\lambda$ and $O_\mu$ are
Morita equivalent if and only if
\[
\mu\in \mathcal N\cdot\lambda.
\]
\end{corollary}

\begin{proof}
Suppose first that $O_\lambda$ and $O_\mu$ are Morita equivalent. A
Morita progenerator $P$ satisfies
\[
O_\mu\cong \End_{O_\lambda}(P).
\]
Since $O_\mu$ is a domain, Lemma~\ref{webber-reduction} forces
$P$ to have rank one; hence it is isomorphic to a projective right ideal
of $O_\lambda$.
By Theorem~\ref{intrth3}, this can occur only when the corresponding
root satisfies $p(\beta)=0$. In the proof of Theorem~\ref{intrth3}, such
an endomorphism ring was shown to be of the form
\[
O_{\lambda'+e_0-e_l},
\qquad
\lambda'=s(\lambda),\quad s\in W_a.
\]
By Lemma~\ref{standard-endrings},
\[
O_{\lambda'+e_0-e_l}
\cong
O_{\sigma^l(\lambda')}.
\]
Since
\[
\sigma^l(\lambda')=\sigma^l s(\lambda)
\]
and $O_\mu\cong O_{\sigma^ls(\lambda)}$, Theorem~\ref{BJ1} gives a
$k\in\Aut(R)$ such that
\[
\mu=k\sigma^ls(\lambda).
\]
Since $k\sigma^ls\in \mathcal N$, the required orbit inclusion
follows.

Conversely, if $\mu\in \mathcal N\cdot\lambda$, then $\mu$ is obtained
from $\lambda$ by affine reflection functors, cyclic relabeling, and
diagram reversal. The first operations give Morita equivalences, while
diagram reversal gives the algebra isomorphism of
Lemma~\ref{diagram-algebra-isomorphism}. Hence $O_\lambda$ and
$O_\mu$ are Morita equivalent.
\end{proof}

\begin{remark}
Without normalization, the scaling isomorphism in
Section~\ref{sect:algebras} gives
\[
O_\lambda\sim_{\rm M}O_\mu
\quad\Longleftrightarrow\quad
\mu\in\mathbb C^\ast \mathcal N\cdot\lambda
\]
for regular parameters.
\end{remark}

\subsection{Some relevant 
work of Yekutieli-Zhang and Losev}

Recall that
the standard derived
Morita equivalence 
is the
one induced by a two-sided tilting complex.
If such a complex $T$ gives an equivalence between a regular
$O_\lambda$ and an algebra $B$, then
Yekutieli-Zhang
\cite[Theorem~0.1(1)]{YZ} give
$
T\cong P[n]
$
for an invertible $O_\lambda$-$B$-bimodule $P$. Thus $B$ is already
Morita equivalent to $O_\lambda$, and the shift introduces no new
endpoints. Moreover, \cite[Theorem~0.1(2)]{YZ} gives
\[
\operatorname{DPic}(O_\lambda)
\cong
\operatorname{Pic}(O_\lambda)\times\mathbb Z,
\qquad
O_\lambda\sim_{\rm dM}O_\mu
\Longleftrightarrow
\mu\in\mathcal N\cdot\lambda
\]
for regular normalized parameters $\lambda,\mu$; the domains
remain parametrized by
$R^+_{\rm fr}/\mathcal N_\lambda$.

Symplectic reflection algebras
are introduced by Etingof and
Ginzburg in \cite{EG}. 
In cyclic type~$A$, 
the corresponding
symplectic reflection
algebra $H_c=H_{1,c}(V, \Gamma)$
is isomorphic to $\mathcal S_{\lambda(c)}$,
for some $\lambda(c)$ determined
by $c$.
Losev proves that symplectic reflection 
algebras whose periods differ
by an integral class are derived equivalent
\cite[Theorem~1.2]{Lo}. 
This in fact
gives the
implication
\[
\lambda(c')\in W_e\cdot\lambda(c)
\quad\Longrightarrow\quad
D^b(H_c\text{-mod})
\simeq
D^b(H_{c'}\text{-mod}).
\]
For regular parameters the averaging idempotent is full, and our
classification together with Yekutieli--Zhang gives the complete
standard derived Morita criterion
\[
H_c\sim_{\rm dM}H_{c'}
\quad\Longleftrightarrow\quad
\lambda(c')\in\mathcal N\cdot\lambda(c).
\]
Thus Losev supplies the integral-period $W_e$-part of the forward
implication, while the additional diagram symmetry and the converse
are accounted for by the full $\mathcal N$-orbit classification.


\section{Proof of Lemma 
\ref{standard-endrings}}
\label{sect:lemma}

\subsection{Proof of Lemma \ref{standard-endrings}(1)}

Throughout,
we use the notation of Section
\ref{subsect:quivervarieties}. We first
construct standard representatives in the orbits
\[
\mathcal R^\lambda_\Gamma(Q_l,(1,\mathbf n)).
\]
We then compute their endomorphism rings and prove that, for $n>0$,
these endomorphism rings are not isomorphic to any generalized Weyl
algebra.

We use the same construction for every framing vertex. Set
\[
\Lambda=\sum_{i=0}^{m-1}\lambda_i,\qquad
\mu_i=\frac{\lambda_0+\cdots+\lambda_i}{\Lambda}.
\]
We retain $\Lambda$ in the matrix formulas even though
$\Lambda=1$ under our normalization. Fix $n>0$ and
$l\in\{0,\ldots,m-1\}$, and put $\blambda=(-n\Lambda,\lambda)$.
Write $V_i=\mathbb C^n$ and let $\epsilon_1,\ldots,\epsilon_n$
be the standard basis. We regard $X_i:V_{i+1}\to V_i$ and
$Y_i:V_i\to V_{i+1}$ as blocks of the endomorphisms $X,Y$ of
$V=\bigoplus_i V_i$. Set
\[
X_l=\sum_{j=1}^{n-1}j\Lambda E_{j,j+1},
\qquad
Y_l=\sum_{j=1}^{n-1}E_{j+1,j}.
\]
For $1\leq i\leq m-1$, with indices taken modulo $m$, put
\[
X_{l+i}=\sum_{j=1}^n
\left((j-1)\Lambda+\sum_{s=1}^i\lambda_{l+s}\right)E_{jj},
\qquad Y_{l+i}=I_n.
\]
Take $v_l=\epsilon_n$ and $w_l=n\Lambda\,\epsilon_n^\ast$
at vertex $l$, extending both maps by zero to the other vertices.

\begin{proposition}
\label{prop:standard-l0}
These data determine a point of
$\mathfrak M^{\blambda}(Q_l,(1,\mathbf n))$.
The matrices $X,Y$ are nilpotent and satisfy
\[
w_lX=0,\qquad Yv_l=0.
\]
\end{proposition}

\begin{proof}
We have $Y_lX_l=\operatorname{diag}((j-1)\Lambda)_{j=1}^n$.
Taking successive differences of the diagonal blocks gives
\eqref{qv2} at every vertex other than $l$. At vertex $l$,
\[
X_lY_l-Y_{l-1}X_{l-1}=\lambda_l I_n-n\Lambda E_{nn}.
\]
Since $v_lw_l=n\Lambda E_{nn}$ and $-w_lv_l=-n\Lambda$,
we obtain \eqref{qv1} and \eqref{qv3}.
Each full turn of the cycle shifts the basis index by one in a
fixed direction or gives zero, so $X^{mn}=Y^{mn}=0$.
The last row of $X_l$ and the last column of $Y_l$ vanish.
\end{proof}

\begin{proposition}
\label{prop:standard-l}
For this representative, the element $\kappa$ in the fractional
ideal formula of \cite{E} is given by
\[
\kappa=1-n\Lambda\,y^{-1}x^{-1}.
\]
\end{proposition}

\begin{proof}
To pass to the right-module convention of \cite{E}, take
\[
\bar X=X^{\mathsf t},\qquad \bar Y=Y^{\mathsf t},\qquad
\bar i=w_l^{\mathsf t},\qquad \bar j=v_l^{\mathsf t}.
\]
On $V_i^\ast$ the right action of $g$ is by $\varepsilon^{-i}$.
Thus $\bar X$ raises the vertex index by one and $\bar Y$ lowers
it by one. Transposing the moment map gives
\[
[\bar X,\bar Y]+\operatorname{diag}(\lambda_0 I_n,\ldots,
\lambda_{m-1}I_n)=\bar i\bar j.
\]
Proposition~\ref{prop:standard-l0} gives
\[
\bar X\bar i=(w_lX)^{\mathsf t}=0,\qquad
\bar j\bar Y=(Yv_l)^{\mathsf t}=0.
\]
Consequently,
\[
(\bar X-xI)^{-1}\bar i=-\bar i x^{-1},
\qquad
\bar j(\bar Y-yI)^{-1}=-\bar j y^{-1}.
\]
Since $\bar j\bar i=w_lv_l=n\Lambda$, we obtain
\[
\kappa
=1-\bar j(\bar Y-yI)^{-1}(\bar X-xI)^{-1}\bar i
=1-n\Lambda\,y^{-1}x^{-1}.
\qedhere
\]
\end{proof}

Transposition leaves both determinants unchanged. Hence the formula
of \cite{E} for the associated fractional right ideal gives
\begin{equation}
\label{ideal-1}
M
=
e_l\det(Y-yI)\mathcal S_\lambda
+
e_l\kappa\det(X-xI)\mathcal S_\lambda .
\end{equation}
By \eqref{equiv}, the corresponding right $O_\lambda$-module is $Me$.
We identify $O_\lambda$ with $A(v)$ by Proposition~\ref{prop1}
and write $P_{n,l}$ for the ideal obtained by multiplying $Me$
on the left by $ey^{m-l}$.

\begin{lemma}
\label{lemma:Pnl}
Assume $n>0$. Then
\[
P_{n,l}=a^{n+1}A(v)+f_{m-l}(h)A(v),
\]
where
\[
f_{m-l}(h)
=
\Lambda^{m-l}
\left(
\prod_{i=l+1}^{m-1}
\left(h+\frac{\lambda_0+\cdots+\lambda_i}{\Lambda}-1\right)
\right)
\left(h+\frac{\lambda_0+\cdots+\lambda_l}{\Lambda}-n-1\right).
\]
Equivalently,
\[
f_{m-l}(h)
=
\Lambda^{m-l}
\left(
\prod_{i=l+1}^{m-1}(h+\mu_i-1)
\right)
(h+\mu_l-n-1).
\]
\end{lemma}

\begin{proof}
Since $X$ and $Y$ are nilpotent, we have
\[
\det(X-xI)=(-x)^{nm},
\qquad
\det(Y-yI)=(-y)^{nm}.
\]
Hence, by \eqref{ideal-1}, the right $O_\lambda$-module $Me$ is given by
\[
e_ly^{nm}\mathcal S_\lambda e
+
e_l(1-n\Lambda y^{-1}x^{-1})x^{nm}\mathcal S_\lambda e.
\]
Put $d=m-l$ and $J=ey^dMe$. Multiplication on the left by $ey^d$
identifies $Me$ with the following right ideal of $O_\lambda$.
\[
J=ey^{(n+1)m-l}\mathcal S_\lambda e
+
e(y^{m-l}x^{m-l}-n\Lambda y^{m-l-1}x^{m-l-1})
x^{(n-1)m+l}\mathcal S_\lambda e.
\]
Write $A=A(v)$ and $f=f_{m-l}$.
Under the normalization $\Lambda=1$ we have
\[
G(h):=ey^dx^de=\prod_{i=l}^{m-1}(h+\mu_i-1),
\qquad
e(y^dx^d-ny^{d-1}x^{d-1})e=f(h).
\]
By the PBW basis, $e_l\mathcal S_\lambda e=x^deA+y^leA$.
Substituting these generators in the expression for $J$ gives
\[
a^{n+1}A+f(h)b^nA
\ \subseteq\ J\ \subseteq\
a^{n+1}A+G(h-n)a^nA+f(h)A.
\]
Indeed, the first summand of $J$ is generated by $a^{n+1}$ and
$a^nG(h)=G(h-n)a^n$, while the second lies in $f(h)A$ and
contains $f(h)b^n$.

By regularity, the two polynomials
\[
a^{n+1}b^{n+1}=\prod_{i=1}^{n+1}v(h-i),
\qquad
f(h)b^na^n=f(h)\prod_{i=0}^{n-1}v(h+i)
\]
have greatest common divisor $f(h)$. Hence $f(h)\in J$.
Moreover,
\[
\gcd\bigl(v(h-n-1),f(h)\bigr)=h+\mu_l-n-1,
\]
which divides $G(h-n)$. Since $v(h-n-1)a^n=a^{n+1}b$, it follows that
$G(h-n)a^n\in a^{n+1}A+f(h)A$.
Thus $P_{n,l}=J=a^{n+1}A+f(h)A$, as claimed.
\end{proof}

Next, we describe the endomorphism ring of $P_{n,l}$ inside the quotient
division ring of $A(v)$. The generalized Weyl algebra $A(v)$ is
$\mathbb Z$-graded by
\[
\deg a=1,
\qquad
\deg h=0,
\qquad
\deg b=-1.
\]
The ideal $P_{n,l}$ is homogeneous, and hence its endomorphism ring is
also $\mathbb Z$-graded.

\begin{proposition}
\label{endom}
The graded components of $\End_{A(v)}(P_{n,l})$ are as follows:
\[
\End_{A(v)}(P_{n,l})_0=\mathbb C[h].
\]
For positive degrees $d>0$,
\[
\End_{A(v)}(P_{n,l})_d
=
\begin{cases}
a^d\mathbb C[h],
& d\geq n+1,\\[0.2cm]
a^d
\left(h+\mu_l-n+d-1\right)\mathbb C[h],
& 1\leq d\leq n.
\end{cases}
\]
For negative degrees $-d<0$, with $d>0$,
\[
\End_{A(v)}(P_{n,l})_{-d}
=
\begin{cases}
f_{m-l}(h)f_{m-l}(h+d)^{-1}b^d\mathbb C[h],
& d\geq n+1,\\[0.2cm]
f_{m-l}(h)f_{m-l}(h+d)^{-1}
\left(h+\mu_l-n-1+d\right)b^d\mathbb C[h],
& 1\leq d\leq n.
\end{cases}
\]
\end{proposition}

\begin{proof}
Using the two generators of $P_{n,l}$, we may write
\[
\End_{A(v)}(P_{n,l})
=
P_{n,l}a^{-n-1}
\cap
P_{n,l}f_{m-l}(h)^{-1}
\]
inside the quotient division ring of $A(v)$.

Writing $P_{n,l}$ degreewise gives
\[
(P_{n,l})_d
=
\begin{cases}
a^d\mathbb C[h],
& d\geq n+1,\\[0.2cm]
a^d\left(h+\mu_l-n+d-1\right)\mathbb C[h],
& 1\leq d\leq n,\\[0.2cm]
f_{m-l}(h)\mathbb C[h],
& d=0,\\[0.2cm]
f_{m-l}(h)b^{-d}\mathbb C[h],
& d<0.
\end{cases}
\]
The asserted formulas now follow by computing the intersection
degreewise. We illustrate the computation for degree $-d$,
where $1\leq d\leq n$.

Write $P=P_{n,l}$ and
$f(h)=f_{m-l}(h)=(h+\mu_l-n-1)F(h)$.
The condition $qf(h)\in P_{-d}$ gives
\[
q=\frac{f(h)}{f(h+d)}r(h)b^d,
\qquad r(h)\in\mathbb C[h].
\]
The remaining condition $qa^{n+1}\in P_{n+1-d}$
is equivalent to
\[
f(h+d)\mid F(h)r(h)\prod_{i=0}^{d-1}v(h+i).
\]
Since $F(h+d)$ divides $v(h+d-1)$, regularity implies
that this is equivalent to
\[
(h+\mu_l-n-1+d)\mid r(h),
\]
as required.
\end{proof}

We now recall a standard notion used to distinguish these endomorphism
rings from generalized Weyl algebras. Let $R$ be a $k$-algebra, let
$w\in R$, and let $\nu\in k$. Denote by $\operatorname{ad}w$ the inner
derivation
\[
(\operatorname{ad}w)(z)=wz-zw.
\]
Set
\[
D(w,\nu)=\{z\in R\mid (\operatorname{ad}w)(z)=\nu z\},
\qquad
D(w)=\bigoplus_{\nu\in k}D(w,\nu).
\]
The element $w$ is called strictly semisimple if $D(w)=R$.

\begin{lemma}
\label{lemma:h-strict}
The element $h$ is strictly semisimple in $\End_{A(v)}(P_{n,l})$.
\end{lemma}

\begin{proof}
The grading described in Proposition~\ref{endom} is the eigenspace
decomposition for $\operatorname{ad}h$. Indeed, elements of degree $d$
satisfy
\[
[h,z]=dz.
\]
Since $\End_{A(v)}(P_{n,l})$ is the direct sum of its homogeneous
components, $h$ is strictly semisimple.
\end{proof}

We shall use the following result of Bavula--Jordan.

\begin{proposition}[{\cite[Proposition~3.26]{BJ}}]
\label{semi}
Let $u\in A(w)\setminus\mathbb C$. Then $u$ is strictly semisimple if and only if there
exists $\Phi\in\Aut(A(w))$ such that
\[
\Phi(u)=\gamma h+\mu
\]
for some $\gamma,\mu\in\mathbb C$ with $\gamma\neq 0$.
\end{proposition}

%
\begin{theorem}
[=Lemma \ref{standard-endrings}(1)]
\label{nonisom}
For $n>0$, the algebra $\End_{A(v)}(P_{n,l})$ is not isomorphic to
$A(w)$ for any polynomial $w(h)$.
\end{theorem}

\begin{proof}
By cyclic relabeling and Lemma~\ref{reflection-endomorphism},
it suffices to consider the case $l=0$. Suppose, for contradiction,
that there is an isomorphism
\[
\Theta:A(w)\longrightarrow \End_{A(v)}(P_{n,0})
\]
for some polynomial $w(h)$.

Since $\End_{A(v)}(P_{n,0})$ is Morita equivalent to $A(v)$, the
algebra $A(w)$ is Morita equivalent to $A(v)$. Hence, by
\cite[Theorem~4.5]{H},
\[
\deg w=\deg v=m.
\]

Let $h_E$ denote the element $h$ in $\End_{A(v)}(P_{n,0})$.
Since $h_E$ is strictly semisimple, the element
$\Theta^{-1}(h_E)$ is strictly semisimple in $A(w)$.
By Proposition~\ref{semi}, after composing $\Theta$ with an
automorphism of $A(w)$ if necessary, we may assume that
\[
\Theta(h)=\gamma h_E+\delta
\]
for some $\gamma,\delta\in\mathbb C$ with $\gamma\neq 0$.
The relations $[h,a]=a$ and $[h,b]=-b$ imply that $\Theta(a)$
and $\Theta(b)$ are homogeneous for the $h_E$-grading, of degrees
$1/\gamma$ and $-1/\gamma$, respectively. In particular,
$1/\gamma\in\mathbb Z$. Conversely, for any nonzero element $z$
of degree $1$ in $\End_{A(v)}(P_{n,0})$, we have
\[
[h,\Theta^{-1}(z)]=\gamma\Theta^{-1}(z),
\]
so $\gamma\in\mathbb Z$. Hence $\gamma=\pm1$.

If $\gamma=-1$, replacing the generators $(a,b,h)$ of the source
algebra by $(b,a,-h)$ replaces $w(h)$ by $w(-h-1)$, without
changing its degree. Thus we may assume that $\gamma=1$.
Setting
\[
\widetilde a:=\Theta(a),
\qquad
\widetilde b:=\Theta(b),
\]
we conclude that $\widetilde a$ and $\widetilde b$ are homogeneous
of degrees $1$ and $-1$, respectively.

By Proposition~\ref{endom}, the degree $1$ and degree $-1$
components of $\End_{A(v)}(P_{n,0})$ are
\[
\End_{A(v)}(P_{n,0})_1
=
a\left(h+\mu_0-n\right)\mathbb C[h],
\]
and
\[
\End_{A(v)}(P_{n,0})_{-1}
=
f_m(h)f_m(h+1)^{-1}
\left(h+\mu_0-n\right)b\,\mathbb C[h].
\]
Therefore
\[
\widetilde a
=
a\left(h+\mu_0-n\right)p(h),
\]
and
\[
\widetilde b
=
f_m(h)f_m(h+1)^{-1}
\left(h+\mu_0-n\right)bq(h)
\]
for some nonzero polynomials $p(h),q(h)\in\mathbb C[h]$.

Using the generalized Weyl algebra relations, we compute
\[
\begin{aligned}
\widetilde b\widetilde a
&=
f_m(h)f_m(h+1)^{-1}
(h+\mu_0-n)bq(h)a(h+\mu_0-n)p(h)
\\
&=
f_m(h)f_m(h+1)^{-1}
(h+\mu_0-n)^2v(h)p(h)q(h+1).
\end{aligned}
\]
For $l=0$, one has
\[
f_m(h+1)
=
\Lambda^m
\left(
\prod_{i=1}^{m-1}(h+\mu_i)
\right)
(h+\mu_0-n),
\]
while
\[
v(h)=\prod_{i=0}^{m-1}(h+\mu_i).
\]
Hence
\[
\frac{v(h)}{f_m(h+1)}
=
\Lambda^{-m}\frac{h+\mu_0}{h+\mu_0-n}.
\]
Therefore
\[
\widetilde b\widetilde a
=
c\,f_m(h)(h+\mu_0-n)(h+\mu_0)p(h)q(h+1)
\]
for some $c\in\mathbb C^\ast$. In particular, its polynomial
degree in $h_E$ satisfies
\[
\deg_{h_E}(\widetilde b\widetilde a)
\geq \deg f_m+2=m+2.
\]

On the other hand, since $ba=w(h)$ in $A(w)$ and
$\Theta(h)=h_E+\delta$, we have
\[
\widetilde b\widetilde a
=\Theta(ba)=w(h_E+\delta).
\]
Consequently,
\[
\deg_{h_E}(\widetilde b\widetilde a)=\deg w=m,
\]
a contradiction.
\end{proof}

\subsection{Proof of Lemma \ref{standard-endrings}(2)}


We compute the endomorphism rings of the standard
ideals corresponding to roots of the form $(1,\mathbf 0)$. 

The case $l=0$ corresponds to the trivial ideal. In this case
\[
P_{0,0}=O_\lambda
\]
and hence
\[
\End_{O_\lambda}(P_{0,0})\cong O_\lambda.
\]
We therefore assume from now on that $1\leq l\leq m-1$.

The corresponding ideal in $\mathcal S_\lambda$ is
\[
e_l y\mathcal S_\lambda+e_l x\mathcal S_\lambda.
\]
To obtain the corresponding ideal in
\[
A(v)\cong O_\lambda,
\]
we multiply on the left by $ey^{m-l}$. This gives
\[
\begin{aligned}
P_{0,l}
&=
ey^{m-l+1}\mathcal S_\lambda e
+
ey^{m-l}x\mathcal S_\lambda e
\\
&=
\langle ey^m,\; ey^{m-l}x^{m-l}\rangle
=
\langle a,\; w_l(h)\rangle,
\end{aligned}
\]
where
\[
w_l(h)
=
h\bigl(h-\lambda_{m-1}\bigr)
\cdots
\bigl(h-(\lambda_{l+1}+\cdots+\lambda_{m-1})\bigr).
\]

A direct computation shows that the endomorphism ring of $P_{0,l}$ is
generated by
\[
a,\qquad h,\qquad b\,w_l(h-1)w_l(h)^{-1}.
\]
This algebra is isomorphic to the generalized Weyl algebra $A(v_l)$,
where
\[
v_l(h)=v(h)\,w_l(h)\,w_l(h+1)^{-1}.
\]
Equivalently,
\begin{equation}
\label{v-pol}
v_l(h)
=
\prod_{k=0}^{l-1}
\left(h+(\lambda_0+\cdots+\lambda_k)\right)
\prod_{k=l}^{m-1}
\left(h+(\lambda_0+\cdots+\lambda_k)-1\right).
\end{equation}

\begin{theorem}
\label{vertalg}
For $1\leq l\leq m-1$, we have
\[
\End_{O_\lambda}(P_{0,l})
\cong
A(v_l)
\cong
O_{\lambda+e_0-e_l}.
\]
\end{theorem}

\begin{proof}
The first isomorphism follows from the computation above. For the second
one, we compare the polynomial \eqref{v-pol} with the polynomial
attached to $O_{\lambda+e_0-e_l}$ by Proposition~\ref{prop1}.

The partial sums of the parameter $\lambda+e_0-e_l$ are
\[
(\lambda_0+\cdots+\lambda_k)+1,
\qquad 0\leq k\leq l-1,
\]
and
\[
\lambda_0+\cdots+\lambda_k,
\qquad l\leq k\leq m-1.
\]
Thus the polynomial associated to $O_{\lambda+e_0-e_l}$ is
\[
\prod_{k=0}^{l-1}
\left(h+(\lambda_0+\cdots+\lambda_k)+1\right)
\prod_{k=l}^{m-1}
\left(h+(\lambda_0+\cdots+\lambda_k)\right).
\]
After replacing $h$ by $h-1$, which does not change the isomorphism
class of the generalized Weyl algebra by Theorem~\ref{BJ}, this becomes
precisely the polynomial $v_l(h)$ in \eqref{v-pol}. Hence
\[
A(v_l)\cong O_{\lambda+e_0-e_l}.
\qedhere
\]
\end{proof}

\begin{theorem}
\label{vertalg1}
For $0\leq l\leq m-1$, we have
\[
O_{\lambda+e_0-e_l}\cong O_{\sigma^l(\lambda)}.
\]
\end{theorem}

\begin{proof}
The case $l=0$ is immediate. Assume $1\leq l\leq m-1$.

By Theorem~\ref{vertalg},
\[
O_{\lambda+e_0-e_l}\cong A(v_l).
\]
On the other hand, by Proposition~\ref{prop1},
\[
O_{\sigma^l(\lambda)}\cong A(w),
\]
where
\[
w(h)
=
\prod_{k=0}^{m-1}
\left(h+(\lambda_l+\cdots+\lambda_{l+k})\right),
\]
with indices understood modulo $m$.

Using the normalization
$
\lambda_0+\cdots+\lambda_{m-1}=1,
$
we compute
\[
w\bigl(h+(\lambda_0+\cdots+\lambda_{l-1})\bigr)
=
\prod_{k=l}^{m-1}
\left(h+(\lambda_0+\cdots+\lambda_k)\right)
\prod_{k=0}^{l-1}
\left(h+1+(\lambda_0+\cdots+\lambda_k)\right).
\]
Comparing this with \eqref{v-pol}, we obtain
\[
w\bigl(h+(\lambda_0+\cdots+\lambda_{l-1})\bigr)
=
v_l(h+1).
\]
By Theorem~\ref{BJ}, shifting the variable does not change the
isomorphism class of the generalized Weyl algebra. Therefore
$
A(w)\cong A(v_l),
$
and hence
$
O_{\sigma^l(\lambda)}
\cong
O_{\lambda+e_0-e_l}.
$
\end{proof}

Lemma \ref{standard-endrings}(2)
is equivalent
to the
above two theorems, and
its proof is now complete.


\section{Morita equivalence classes of
\texorpdfstring{$A(v)$}{A(v)}}
\label{sec:gwa-morita}

In this section we translate the action of the full normalizer
$\mathcal N$ on the parameter space of the algebras $O_\lambda$ into
an explicit action on
generalized Weyl algebras $A(v)$. This gives a concrete description of
Morita equivalence classes of such generalized Weyl algebras in terms of
affine Weyl group orbits.

Using Proposition~\ref{prop1}, we identify the normalized CBH
parameter space with the space of ordered root configurations
\[
(\alpha_1,\ldots,\alpha_{m-1},0),
\]
where \(0\) is the distinguished final root. Equivalently, we use the
ordered nonzero-root coordinates
\[
\alpha=(\alpha_1,\ldots,\alpha_{m-1})\in\mathbb C^{m-1}.
\]
The full normalizer \(\mathcal N\) acts on this ordered parameter space.
For a general element of \(\mathcal N\), this parameter transport
records a Morita equivalence, not an algebra homomorphism
\(O_\lambda\to O_{s(\lambda)}\). The map
\[
\alpha\longmapsto
v_\alpha(h)=h\prod_{i=1}^{m-1}(h-\alpha_i)
\]
forgets the ordering of the nonzero roots. Thus the action below is,
strictly speaking, an action on ordered root coordinates rather than
on ordinary polynomials. We now describe this action explicitly.

Define an action of $\mathcal N$ on $\mathbb C^{m-1}$ by
\begin{align}
\label{wact6}
s_0(t_j)
&=
\begin{cases}
-t_1+2, & j=1,\\
-t_1+t_j+1, & j\neq 1,
\end{cases}
\\[0.2cm]
\label{wact7}
s_i(t_j)
&=
\begin{cases}
t_j, & j\neq i,i+1,\\
t_{i+1}, & j=i,\\
t_i, & j=i+1,
\end{cases}
\qquad
1\leq i\leq m-2,
\\[0.2cm]
\label{wact8}
s_{m-1}(t_j)
&=
\begin{cases}
t_j-t_{m-1}, & j\neq m-1,\\
-t_{m-1}, & j=m-1,
\end{cases}
\\[0.2cm]
\label{wact9}
\sigma(t_j)
&=
\begin{cases}
1-t_1+t_{j+1}, & j\leq m-2,\\
1-t_1, & j=m-1.
\end{cases}
\\[0.2cm]
\label{wact10}
\iota(t_j)
&=t_1-t_{m-j+1},
\qquad 1\leq j\leq m-1,
\end{align}
where $t_m:=0$ in \eqref{wact10}.

Let
\[
v(h)=(h-\alpha_1)\cdots(h-\alpha_m).
\]
By Theorem~\ref{BJ},
\[
A(v(h))\cong A(v(h+\alpha_m)).
\]
Thus, up to isomorphism, every generalized Weyl algebra of this form may
be represented by a polynomial depending on $m-1$ parameters. We shall
use the shifted normalization
\[
v_\alpha(h)=h(h-\alpha_1)\cdots(h-\alpha_{m-1}).
\]
This differs from the convention in Proposition~\ref{prop1}(2) by the
replacement $h\mapsto h-1$.

\begin{lemma}
\label{W-action}
Let
\[
v_\alpha(h)=h(h-\alpha_1)\cdots(h-\alpha_{m-1}).
\]
Then, under the identification with ordered root coordinates, the
action of \(\mathcal N\) on normalized CBH parameters is given by
\eqref{wact6}--\eqref{wact10}. For \(s\in\mathcal N\), we write
\[
v_{s(\alpha)}(h)
=
h\prod_{i=1}^{m-1}
\bigl(h-(s(\alpha))_i\bigr)
\]
for the polynomial associated with the transformed ordered root data.
If $w_0$ is the longest element of $W_{\rm fin}$ and
$\vartheta=w_0\iota$, then
\[
\vartheta(\alpha_1,\ldots,\alpha_{m-1})
=(-\alpha_1,\ldots,-\alpha_{m-1}),
\]
and $v_{-\alpha}(h)=(-1)^m v_\alpha(-h)$.
\end{lemma}

\begin{proof}
The formulas for the affine reflections and $\sigma$ follow from
Proposition~\ref{prop1}. From
$(\iota\lambda)_i=\lambda_{-i}$ and the successive-difference
coordinates in Proposition~\ref{prop1}(2), one obtains
\[
(\iota\alpha)_j=\alpha_1-\alpha_{m-j+1},
\qquad \alpha_m=0.
\]
The longest finite-Weyl element satisfies
$(w_0\alpha)_j=\alpha_{m-j+1}-\alpha_1$, which gives the global sign
formula. The polynomial identity follows directly from the definition
of $v_\alpha$.
\end{proof}

\begin{corollary}
\label{thm:gwa-isom}
For regular normalized parameters,
\[
A(v_\alpha)\cong A(v_\beta)
\quad\Longleftrightarrow\quad
\beta\in\Aut(R)\cdot\alpha.
\]
\end{corollary}

\begin{theorem}
\label{thm:gwa-morita}
Let
\[
v(h)=h(h-\alpha_1)\cdots(h-\alpha_{m-1})
\quad 
\mbox{and} \quad
w(h)=h(h-\beta_1)\cdots(h-\beta_{m-1})
\]
be polynomials corresponding to regular normalized parameters. Then $A(v)$ and
$A(w)$ are Morita equivalent if and only if
\[
(\alpha_1,\ldots,\alpha_{m-1})
\quad \text{and} \quad
(\beta_1,\ldots,\beta_{m-1})
\]
belong to the same $\mathcal N$-orbit in $\mathbb C^{m-1}$. Equivalently,
this is the orbit relation for
\[
\mathcal N\cong
\mathbb Z^{m-1}\rtimes\Aut(R),
\]
where $\mathbb Z^{m-1}$ acts by translations,
$W_{\rm fin}\cong S_m$ acts as the Weyl group of type $A_{m-1}$, and,
for $m\geq3$,
\[
\Aut(R)=W_{\rm fin}\times\langle\vartheta\rangle,
\]
where $\vartheta$ acts by global sign. It commutes with
$W_{\rm fin}$ and conjugates the translation by $n$ to the translation
by $-n$. For $m=2$, $\Aut(R)=W_{\rm fin}$ and no additional factor is
adjoined.
\end{theorem}

\begin{proof}
By Lemma~\ref{W-action}, Corollary~\ref{O-equiv} may be translated into
the generalized Weyl algebra parameters as follows: $A(v_\alpha)$ and
$A(v_\beta)$ are Morita equivalent if and only if $v_\beta$ belongs to
the $\mathcal N$-orbit of $v_\alpha$.

Let $\epsilon_1,\ldots,\epsilon_{m-1}$ denote the standard basis of
$\mathbb C^{m-1}$. We identify the polynomial $v_\alpha$ with the vector
\[
\alpha=\sum_{i=1}^{m-1}\alpha_i\epsilon_i\in \mathbb C^{m-1}.
\]
The actions \eqref{wact6}--\eqref{wact8} may be represented inside
\[
\GL_{m-1}(\mathbb C)\rtimes\mathbb C^{m-1}
\]
as follows:
\begin{align*}
s_0
&\mapsto
\left(
\sum_{j=1}^{m-1}
[(1-\delta_{1j})E_{jj}-E_{j1}],
\,
\epsilon_1+\sum_{i=1}^{m-1}\epsilon_i
\right),
\\[0.3cm]
s_i
&\mapsto
\left(
\sum_{\substack{j=1 \\ j\neq i,i+1}}^{m-1}E_{jj}
+
E_{i,i+1}
+
E_{i+1,i},
\,
{\bf 0}
\right),
\qquad
1\leq i\leq m-2,
\\[0.3cm]
s_{m-1}
&\mapsto
\left(
\sum_{j=1}^{m-1}
[(1-\delta_{j,m-1})E_{jj}-E_{j,m-1}],
\,
{\bf 0}
\right).
\end{align*}
A direct computation gives
\[
p_i
=
(s_i\cdots s_{m-2})
\,\sigma\,
(s_0s_1\cdots s_{i-1})
\mapsto
(I_{m-1},-\epsilon_i),
\qquad
1\leq i\leq m-2,
\]
and
\begin{equation}
\label{shif}
p_{m-1}
=
\sigma s_0s_1\cdots s_{m-2}
\mapsto
(I_{m-1},-\epsilon_{m-1}).
\end{equation}
Hence the elements $p_1,\ldots,p_{m-1}$ generate the translation action
of $\mathbb Z^{m-1}$ on $\mathbb C^{m-1}$.

Moreover, the elements
\begin{equation}
\label{symm}
p_1^2p_2\cdots p_{m-1}s_0,
\qquad
s_1,\ldots,s_{m-1},
\end{equation}
generate the finite Weyl group action of type $A_{m-1}$ on
$\mathbb C^{m-1}$. Adjoining
$\vartheta=w_0\iota$, which acts as $-I_{m-1}$, gives, for $m\geq3$,
$\Aut(R)=W_{\rm fin}\times\langle\vartheta\rangle$.  Thus the full
normalizer is
\[
\mathcal N\cong
\mathbb Z^{m-1}\rtimes\Aut(R).
\]
For $m=2$ the same formula holds with $\Aut(R)=W_{\rm fin}$.
The theorem follows.
\end{proof}

\begin{remark}[Independence of root ordering]
The orbit condition in Theorem~\ref{thm:gwa-morita} is independent of
the chosen ordering of the nonzero roots, since their permutations
belong to \(W_{\rm fin}\subseteq\mathcal N\). It is also independent
of the choice of distinguished root: the action of
\(W_{\rm fin}\cong S_m\) permutes all \(m\) roots and then
renormalizes the root coordinates by translating the newly
distinguished root to \(0\).
\end{remark}


\section{The Conze embedding and the standard ideals}
\label{sec:conze}

Crawley--Boevey proved that, if
$\nu=\operatorname{Tr}_{\mathrm{reg}}(\lambda)$, there is an
embedding
\[
\psi_\lambda:O_\lambda
\lhook\joinrel\longrightarrow
C_\nu:=
\mathbb C\langle z,\partial\rangle/
(\partial z-z\partial-\nu)
\]
which induces an isomorphism of quotient division rings
\cite[Corollary~11.7]{CBC}. Under our normalization
$\sum_i\lambda_i=1$, one has $\nu=1$, and hence $C_\nu$ is the first
Weyl algebra
\[
B:=A_1=
\mathbb C\langle z,\partial\rangle/
(\partial z-z\partial-1).
\]
Crawley--Boevey's result gives the ambient birational realization
$O_\lambda\subset B$. We refine it at the level of standard ideals:
we compute the Weyl ideal obtained from $P_{n,l}$ and compare the two
idealizers.

Write $A=A(v_\lambda)\cong O_\lambda$ as in
Proposition~\ref{prop1}, and put
\[
\mu_i=\lambda_0+\cdots+\lambda_i,
\qquad
v_\lambda(h)=\prod_{i=0}^{m-1}(h+\mu_i),
\qquad
E_B:=z\partial.
\]
For each framing label $l$, the following explicit birational
embedding is a convenient Conze chart:
\begin{equation}
\label{eq:standard-conze-chart}
\jmath_l:A\lhook\joinrel\longrightarrow B,
\qquad
a\longmapsto z,
\quad
h\longmapsto E_B+1-\mu_l,
\quad
b\longmapsto
\frac{v_\lambda(E_B+1-\mu_l)}{E_B+1}\,\partial.
\end{equation}
The last coefficient is a polynomial because
$v_\lambda(E_B+1-\mu_l)$ is divisible by $E_B+1$. Direct substitution
verifies the generalized Weyl algebra relations, and inverting $z$
shows that \eqref{eq:standard-conze-chart} identifies the quotient
division rings of $A$ and $B$.

\begin{theorem}
\label{thm:standard-conze-ideal}
Let $\lambda$ be regular and normalized, let $n>0$, and let $P_{n,l}$
be the standard ideal of Lemma~\ref{lemma:Pnl}. Set
\[
J_{n,l}:=\jmath_l(P_{n,l})B.
\]
Then
\begin{equation}
\label{eq:standard-weyl-ideal}
J_{n,l}=z^{n+1}B+(E_B-n)B.
\end{equation}
Consequently, there is a unital injective homomorphism
\begin{equation}
\label{eq:end-pnl-dxn}
\End_{O_\lambda}(P_{n,l})
\lhook\joinrel\longrightarrow
\End_B(J_{n,l})
=\mathcal D(V_n)
\cong\mathcal D(X_n),
\end{equation}
where
\[
V_n:=\operatorname{span}_{\mathbb C}
\{z^j:j\geq0,\ j\neq n\},
\qquad
\mathcal D(V_n):=
\{D\in\mathbb C(z)[\partial]:D(V_n)\subseteq V_n\},
\]
and
\[
X_n:=
\operatorname{Spec}\bigl(\mathbb C+z^{n+1}\mathbb C[z]\bigr).
\]
Here
\[
\mathcal D(X_n):=
\mathcal D\bigl(\mathbb C+z^{n+1}\mathbb C[z]\bigr)
\]
denotes the ring of differential operators on the affine curve
$X_n$.
Inside the common quotient division ring, the image of the first arrow
in \eqref{eq:end-pnl-dxn} is
\begin{equation}
\label{eq:conze-lattice-image}
\{q\in\mathcal D(V_n):qP_{n,l}\subseteq P_{n,l}\}.
\end{equation}
\end{theorem}

\begin{proof}
By Lemma~\ref{lemma:Pnl}, after omitting a nonzero scalar factor,
\[
P_{n,l}=a^{n+1}A+
(h+\mu_l-n-1)
\prod_{i=l+1}^{m-1}(h+\mu_i-1)A.
\]
Applying \eqref{eq:standard-conze-chart} gives
\[
J_{n,l}=z^{n+1}B+G(E_B)B,
\qquad
G(E_B)=(E_B-n)
\prod_{i=l+1}^{m-1}(E_B+\mu_i-\mu_l).
\]
On the other hand,
\[
z^{n+1}\partial^{n+1}
=\prod_{r=0}^{n}(E_B-r)
\in z^{n+1}B.
\]
Regularity gives $\mu_i-\mu_l\notin\mathbb Z$ for $i\neq l$, so
\[
\gcd\!\left(G(E_B),\prod_{r=0}^{n}(E_B-r)\right)=E_B-n.
\]
B\'ezout's identity in $\mathbb C[E_B]$ therefore gives
\[
J_{n,l}=z^{n+1}B+(E_B-n)B,
\]
proving \eqref{eq:standard-weyl-ideal}.

We identify the quotient division rings through $\jmath_l$. For a
rank-one projective right ideal, its endomorphism ring is its left
idealizer in that division ring. Thus
\[
\End_A(P_{n,l})
=
\{q:qP_{n,l}\subseteq P_{n,l}\},
\qquad
\End_B(J_{n,l})
=
\{q:qJ_{n,l}\subseteq J_{n,l}\}.
\]
If $qP_{n,l}\subseteq P_{n,l}$, then
$qJ_{n,l}=qP_{n,l}B\subseteq P_{n,l}B=J_{n,l}$.
This proves the first arrow in \eqref{eq:end-pnl-dxn} and the image
description \eqref{eq:conze-lattice-image}.

Finally, \eqref{eq:standard-weyl-ideal} gives
$J_{n,l}\mathbb C[z]=V_n$, since
$(E_B-n)z^j=(j-n)z^j$. The Cannings--Holland correspondence identifies
$\End_B(J_{n,l})$ with $\mathcal D(V_n)$ \cite{CH}. The
vanishing-order sequence of $V_n$ is
\[
0,1,\ldots,n-1,n+1,n+2,\ldots,
\]
so its Calogero--Moser index, equivalently its differential genus, is
$n$. The differential-genus normal form
therefore gives $\mathcal D(V_n)\cong\mathcal D(X_n)$; see
\cite[Theorem~5.1 and \S8]{BW3}.
\end{proof}

\begin{remark}[Comparison with Crawley--Boevey]
For $P=O_\lambda$, extension gives $PB=B$, and the idealizer inclusion
above is Crawley--Boevey's original embedding
$O_\lambda\hookrightarrow B$. Theorem~\ref{thm:standard-conze-ideal}
goes one step further: for the nonfree standard ideal $P_{n,l}$ it
identifies the extended Weyl ideal explicitly and replaces the ambient
Weyl algebra by the singular-curve differential-operator ring
$\mathcal D(X_n)$. In particular, it identifies the quiver parameter
$n$ with the differential genus of the resulting Weyl idealizer.
\end{remark}

\begin{corollary}
\label{cor:stratum-conze-embedding}
Let $n>0$. If
\[
P\in\mathcal R^\lambda_\Gamma
(Q_l,(1,n,\ldots,n)),
\]
then there exists a unital injective homomorphism
\[
\End_{O_\lambda}(P)
\lhook\joinrel\longrightarrow
\mathcal D(X_n).
\]
\end{corollary}

\begin{proof}
The group $G_\Gamma$ acts transitively on this stratum, so all its
ideals have isomorphic endomorphism rings. Hence
\[
\End_{O_\lambda}(P)
\cong\End_{O_\lambda}(P_{n,l}),
\]
and the assertion follows from
Theorem~\ref{thm:standard-conze-ideal}.
\end{proof}

The corollary is an existence statement for endomorphism rings; it does
not assert that extension of every ideal in the stratum through one
fixed Conze embedding has Berest--Wilson index $n$.

\appendix

\section{The BGK lattice of the standard representative}
\label{subsec:bgk-standard-lattice}

In this appendix, we
record the representative corresponding 
to $P_{n,l}$ in
the 
Baranovsky-Ginzburg-Kuznetsov
(BGK)
adelic Grassmannian model \cite{BGK}. Besides making the
representative statement precise, the calculation explains the
occurrence of the cusp $X_n$ in Section~\ref{sec:conze}.

Put
\[
N:=mn,\qquad
R_x:=\mathbb C[x]\mathbin{\#}\Gamma,\qquad
R_x^{\mathrm{rat}}:=\mathbb C(x)\mathbin{\#}\Gamma .
\]
The fractional right $\mathcal S_\lambda$-module used in
\eqref{ideal-1} is the $y$-adapted representative
\[
M_y=e_l(-y)^N\mathcal S_\lambda+
e_l\kappa(-x)^N\mathcal S_\lambda,
\qquad
\kappa=1-n\Lambda y^{-1}x^{-1},
\]
up to multiplying its generators by nonzero scalars. Eshmatov's
$x$-adapted form \cite[Corollary~2]{E} is the isomorphic fractional
module
\begin{equation}
\label{eq:bgk-Mx}
M_x=e_lx^N\mathcal S_\lambda+
e_l\eta(-y)^N\mathcal S_\lambda,
\qquad
M_y=e_l\kappa M_x,
\end{equation}
where $e_l\eta$ is the inverse of $e_l\kappa$ in the rational
$e_l$-corner. Under the full-idempotent equivalence $M\mapsto Me$, the
module $M_xe$ is isomorphic to $P_{n,l}$; equivalently, $M_x$ is an
$x$-adapted Morita lift of that projective class.

\begin{proposition}[BGK representative of the standard stratum]
\label{prop:bgk-standard-lattice}
Assume that $\lambda$ is regular and $n>0$. In the $x$-adapted
trivialization \eqref{eq:bgk-Mx}, the BGK de Rham lattice is
\begin{equation}
\label{eq:bgk-Ux}
U^x_{\lambda,n,l}:=\operatorname{DR}(M_x)
=
\mathbb C e_lx^{-N}\oplus e_lx\mathbb C[x]
\subset e_lR_x^{\mathrm{rat}}.
\end{equation}
After the $\Gamma$-invariant rational gauge $x^N$, it becomes
\begin{equation}
\label{eq:bgk-Ucan}
U^{\mathrm{can}}_{\lambda,n,l}:=x^NU^x_{\lambda,n,l}
=
e_l\bigl(\mathbb C+x^{N+1}\mathbb C[x]\bigr).
\end{equation}
If $t=x^m$, then its framed right-character component is
\begin{equation}
\label{eq:bgk-framed-component}
U^{\mathrm{can}}_{\lambda,n,l}e_l
=
e_l\bigl(\mathbb C+t^{n+1}\mathbb C[t]\bigr).
\end{equation}
After suppressing the factor $e_l$, the last space is the coordinate
lattice
\[
\mathcal O(X_n)=\mathbb C+t^{n+1}\mathbb C[t].
\]
The lattice \eqref{eq:bgk-Ux} represents the projective class
$P_{n,l}$, and $P_{n,l}$ represents the $G_\Gamma$-orbit
\[
\mathcal R^\lambda_\Gamma
\bigl(Q_l,(1,n,\ldots,n)\bigr).
\]
\end{proposition}

\begin{proof}
For $k=qm+r$, where $q\in\mathbb Z$ and $0\leq r<m$, define
\[
S_l(k):=q\Lambda+\sum_{a=1}^{r}\lambda_{l+a},
\]
with cyclic indices and with the empty sum equal to zero. Thus
$S_l(0)=0$ and $S_l(N)=n\Lambda$. In the polynomial representation,
the aligned monomials
\[
u_k:=e_lx^k=x^ke_{l+k}
\]
are eigenvectors of the Euler operator $E_\lambda:=-xy$:
\[
E_\lambda u_k=S_l(k)u_k.
\]

Applying de Rham reduction to \eqref{eq:bgk-Mx} gives
\begin{equation}
\label{eq:bgk-raw-DR}
U^x_{\lambda,n,l}
=
e_lx^NR_x+D_{\lambda,n,l}R_x,
\qquad
D_{\lambda,n,l}:=e_l\eta(-y)^N.
\end{equation}
A direct normal-ordering calculation in the rational operator algebra
gives
\begin{equation}
\label{eq:bgk-indicial-operator}
D_{\lambda,n,l}
=
e_lx^{-N}
\prod_{q=1}^{N}\bigl(E_\lambda-S_l(q)\bigr).
\end{equation}
For completeness, put $c=n\Lambda$. Since
\[
\kappa=(E_\lambda+c)E_\lambda^{-1},
\qquad
e_l\eta=e_lE_\lambda(E_\lambda+c)^{-1},
\]
and $E_\lambda$ acts on $u_{k-N}$ by $S_l(k)-c$, the rational factor
$e_l\eta$ contributes
\[
\frac{S_l(k)-S_l(N)}{S_l(k)-S_l(0)}.
\]
On the other hand, repeated application of $-y$ gives
\[
(-y)^Nu_k
=
\left(
\prod_{q=0}^{N-1}\bigl(S_l(k)-S_l(q)\bigr)
\right)u_{k-N}.
\]
Cancellation in the rational operator algebra removes the factor with
$q=0$ and inserts the factor with $q=N$, proving
\eqref{eq:bgk-indicial-operator}. The cancellation is performed before
evaluating on $u_0$, so the formula also applies when $k=0$.

It follows that, for $k\geq0$,
\begin{equation}
\label{eq:bgk-D-on-monomials}
D_{\lambda,n,l}u_k
=
\left(
\prod_{q=1}^{N}\bigl(S_l(k)-S_l(q)\bigr)
\right)e_lx^{k-N}.
\end{equation}
To check injectivity, suppose first that $k>q$ and write
$k-q=am+r$, with $a\geq0$ and $0\leq r<m$. Then
\[
S_l(k)-S_l(q)
=
a\Lambda+\sum_{s=1}^{r}\lambda_{l+q+s}.
\]
If $r=0$, then $a>0$; if $r>0$, the sum is over a nonempty proper
cyclic interval. Under our normalization $\Lambda=1$, and
\eqref{regularity-interval} makes this difference nonzero. Reversing
$k$ and $q$ treats the case $k<q$, so $S_l$ is injective.
Consequently, the coefficient in \eqref{eq:bgk-D-on-monomials}
vanishes exactly for $k=1,\ldots,N$. Hence
\[
D_{\lambda,n,l}R_x
=
\mathbb C e_lx^{-N}\oplus e_lx\mathbb C[x].
\]
This space already contains $e_lx^NR_x$, so
\eqref{eq:bgk-raw-DR} proves \eqref{eq:bgk-Ux}.
Equations \eqref{eq:bgk-Ucan} and
\eqref{eq:bgk-framed-component} follow by multiplying by $x^N$ and
then taking the right $e_l$-component.

The de Rham and inverse $\operatorname{Diff}$ constructions of
\cite[Theorems~2.4 and~2.6]{BGK} are mutually inverse for a regular
parameter (their convention is $[y,x]=\tau$, so here
$\tau=-\lambda$). They identify the rational-gauge orbit of
$U^x_{\lambda,n,l}$ with the isomorphism class of $M_x$. Together
with \eqref{eq:bgk-Mx} and the full-idempotent equivalence, this
identifies that orbit with the projective class $P_{n,l}$.
Proposition~\ref{prop:standard-l} and Lemma~\ref{lemma:Pnl} identify
the chosen quiver point with this ideal, while transitivity of
$G_\Gamma$ on the quiver variety shows that $P_{n,l}$ is a
$G_\Gamma$-orbit representative for the displayed stratum.

There is also a useful check on the label. From \eqref{eq:bgk-Ucan},
\[
\frac{e_lR_x}{U^{\mathrm{can}}_{\lambda,n,l}}
=
\bigoplus_{k=1}^{mn}\mathbb C e_lx^k.
\]
Each right character of $\Gamma$ occurs exactly $n$ times in this
quotient, recording the dimension vector $(n,\ldots,n)$, while the
left idempotent $e_l$ records the framing vertex.
\end{proof}

\begin{remark}
\label{rem:bgk-representative-level}
The proposition is a representative statement, not a constancy
statement. The literal subspace \eqref{eq:bgk-Ux} depends on the chosen
$x$-adapted trivialization; its rational-gauge class is the intrinsic
datum. A general ideal in the same stratum need not have the same
literal lattice, although transitivity gives an isomorphic
endomorphism ring. The full space \eqref{eq:bgk-Ucan} remains a colored
$\Gamma$-graded lattice; only its framed component
\eqref{eq:bgk-framed-component} is identified with the scalar cusp
$X_n$. Moreover, this family represents the standard strata with
dimension vector $(1,n,\ldots,n)$, not every framed-root stratum at the
fixed parameter.
\end{remark}


\bibliographystyle{amsalpha}

\end{document}